\documentclass[english]{article}
\usepackage{amsmath}
\usepackage{amssymb}
\usepackage{esint}
\usepackage{enumitem}
\usepackage[colorlinks,
linkcolor=red,
anchorcolor=blue,
citecolor=green
]{hyperref}
\usepackage{doi}
\allowdisplaybreaks[4]
\makeatletter

\title {Isolated Boundary Singularities for a Critical Semilinear Elliptic Inequality}

\usepackage[exercise]{amsthm}
\theoremstyle{plain}

\newtheorem{thm}{Theorem}[section]

\newtheorem{prop}[thm]{Proposition}
\newtheorem{lem}[thm]{Lemma}
\newtheorem{cla}[thm]{Claim}

\theoremstyle{definition}

\theoremstyle{remark}
\newtheorem{rmk}[thm]{Remark}

\newtheoremstyle{note}% name
{3pt}%      Space above
{3pt}%      Space below
{}%         Body font
{}%         Indent amount (empty = no indent, \parindent = para indent)
{\itshape}% Thm head font
{:}%        Punctuation after thm head
{.5em}%     Space after thm head: " " = normal interword space;
{}%         Thm head spec (can be left empty, meaning `normal')

\theoremstyle{note}

\newtheoremstyle{citing}% name
{3pt}%      Space above, empty = `usual value'
{3pt}%      Space below
{\itshape}% Body font
{}%         Indent amount (empty = no indent, \parindent = para indent)
{\bfseries}% Thm head font
{.}%        Punctuation after thm head
{.5em}%     Space after thm head: " " = normal interword space;
{\thmnote{#3}}% Thm head spec

\theoremstyle{citing}
\newtheoremstyle{break}% name
{9pt}%      Space above, empty = `usual value'
{9pt}%      Space below
{\itshape}% Body font
{}%         Indent amount (empty = no indent, \parindent = para indent)
{\bfseries}% Thm head font
{.}%        Punctuation after thm head
{\newline}% Space after thm head: \newline = linebreak
{}%         Thm head spec

\theoremstyle{break}

\theoremstyle{exercise}

\swapnumbers

\usepackage{babel}

\makeatother

\usepackage{babel}

\numberwithin{equation}{section}

\begin{document}
\author{Yaru Dong\quad and \quad Shiguang Ma}
\date{}
\maketitle 
\begin{abstract}
This paper investigates the asymptotic behavior near the origin
of positive solutions to the critical semilinear elliptic inequality
\[
0\leq-\Delta u\leq u^{\frac{N+1}{N-1}}
\]
in the upper half-space $\mathbb R^N_+$, with  prescribed smooth nonnegative Dirichlet data on $\partial\mathbb R^N_+\setminus\{0\}$. We give a complete classification of isolated boundary singularities at the origin for both homogeneous and nonhomogeneous Dirichlet data. The three mutually exclusive possibilities are a removable singularity, a singularity of Poisson-kernel type, and a critical weak singularity. For nonhomogeneous data, this classification is formulated in terms of the difference between the solution and the Poisson extension of the boundary data. 
\end{abstract}

\section{ Introduction}
Throughout this paper, we assume $N\geq3$. Let 
\[
    \mathbb{R}^N_+ = \{(x', x_N)\in\mathbb{R}^{N-1}\times\mathbb{R}: x_N > 0 \},
\]
 and
\[
\partial \mathbb{R}^N_+ = \{(x', x_N)\in\mathbb{R}^{N-1}\times\mathbb{R}: x_N = 0 \}.
\]
denote the upper half-space and its boundary, respectively.

We study the behavior near the origin of positive solutions of the critical semilinear elliptic inequality
\begin{equation} \label{eq:1.0}  
 0\le -\Delta u\le u^{\frac{N+1}{N-1} }, \qquad  \text{in } \mathbb{R}^N_+.  
\end{equation}
subject to prescribed smooth nonnegative Dirichlet data on $\partial \mathbb{R}^N_+\setminus\{0\}$, including homogeneous data. Our aim is to classify the possible isolated boundary singularities and to determine their asymptotic behavior under Poisson-kernel normalization. In the nonremovable case with zero boundary atomic mass, we also establish a positive lower bound for the $\liminf$ of a logarithmically normalized remainder.

The exponent $p_c=\frac{N+1}{N-1}$ is determined by the interaction between the nonlinear scaling and the boundary geometry. For $p > 1$, the inequality $0\le -\Delta u\leq u^p$ is invariant under
$$
u_\lambda(x)=\lambda^{2/(p-1)}u(\lambda x),\qquad \lambda>0.
$$
The Poisson kernel with a pole at the origin is proportional to $\frac{x_N}{|x|^{N}}$ and is homogeneous of degree $1-N$. The two scaling exponents coincide when $\frac{2}{p-1}=N-1$, namely when $p=p_c$. The role of the exponent $\frac{N+1}{N-1}$ in boundary regularity for superlinear elliptic problems goes back to the work of Brezis and Turner \cite{BrezisTurner1977}. This boundary critical exponent is distinct from the Sobolev critical
exponent $\frac{N+2}{N-2}$.

The theory of interior isolated singularities provides a useful starting point  for the boundary value problem considered here (see, for example, the monograph  of V\'eron \cite{veron1996singularities}). For the source equation $-\Delta u=u^p$, Lions \cite{Lions1980} and Aviles \cite{aviles1987local} studied , respectively, the subcritical range and the borderline exponent $p=\frac{N}{N-2}$ associated with the fundamental-solution scale. Meanwhile, Caffarelli, Gidas, and Spruck \cite{gidas1989asymptotic} established the theory for the Sobolev critical case. These results illustrate the role of the nonlinear exponent in determining the asymptotic structure of
singular solutions.

For differential inequalities, Taliaferro \cite{taliaferro2001isolated,taliaferro2006isolated} investigated positive solutions of $0\leq-\Delta u\leq f(u)$ in punctured neighborhoods of an interior point, including growth estimates and conditions for asymptotic
radiality or harmonicity. More recently, Ma and Zang \cite{ma2025isolated} obtained a classification of  interior isolated  singularities for a class of critical
quasilinear elliptic inequalities involving the $p$-Laplacian. In the boundary setting, the role of the fundamental solution is assumed by the Poisson kernel, and estimates must account for the vanishing of the solution at the boundary.

Boundary singularities have been studied  for both absorption and source equations. Gmira and V\'eron \cite{gmira1991boundary} concerned equations with absorption, $-\Delta u+u^p=0$. For the corresponding equation with a source term, $-\Delta u=u^p$, Bidaut-V\'eron and Vivier
\cite{BidautVeronVivier2000} obtained a priori estimates and existence results for boundary value problems with measure data in the subcritical
range $1<p<\frac{N+1}{N-1}$. Such problems were also studied in the supercritical
setting by Bidaut-V\'eron, Hoang, Nguyen, and V\'eron
\cite{BidautVeronHoangNguyenVeron2015}, who established existence criteria involving boundary capacities. Turning to the local behavior near an isolated boundary singularity, Bidaut-V\'eron, Ponce, and V\'eron \cite[Theorem~1.3]{bidaut2011isolated} classified positive solutions at the critical exponent $p=\frac{N+1}{N-1}$, identifying a logarithmic correction to the Poisson-kernel scale. Specifically, let $\Omega\subset \mathbb{R}^{N}$ be a smooth domain with $0\in\partial\Omega$.   For homogeneous Dirichlet data, a positive solution $u\in C^2(\Omega)\cap C^0(\overline{\Omega}\setminus \{0\})$ of
\begin{equation}
\label{eq:1.1}
\begin{cases}
-\Delta u = u^{\frac{N+1}{N-1}} & \text{in } \Omega, \\
u \geq 0 & \text{in } \Omega , \\
u = 0 & \text{on } \partial\Omega  \setminus\{0\}.
\end{cases}
\end{equation}
either extends continuously to the origin or satisfies 
\begin{equation}\label{eq:asy}
\lim_{\substack{x\to0\\ x\in\Omega}}
\left|
|x|^{N-1}
\left(\log\frac{1}{|x|}\right)^{\frac{N-1}{2}}u(x)
-\kappa\frac{x_N}{|x|}
\right|=0
\end{equation}
where $\kappa$ is a positive constant depending only on the dimension $N$.

The singular behavior described above is realized by the solutions constructed by del Pino, Musso and Pacard \cite[Theorem~1.1]{DelPinoMussoPacard2007}. They established the existence of positive very weak solutions in smooth bounded domains with prescribed finite number of  isolated boundary singularities, under  zero Dirichlet boundary conditions away from these points, for exponents equal to or slightly larger than $\frac{N+1}{N-1}$.

Passing from these results for the equation to the inequality  \eqref{eq:1.0} requires both a broader classification and additional estimates. Indeed, the inequality allows positive harmonic functions, including the Poisson-kernel solutions $u(x)=C \frac{x_N}{|x|^{N}}$, $C>0$, which must therefore be included
in the classification. At the same time, arguments based on the identity $-\Delta u=u^{\frac{N+1}{N-1}}$ cannot be applied directly. The asymptotic formula \eqref{eq:asy} also does not yield convergence itself after division by $\frac{x_N}{|x|}$, since
this factor may tend to zero along tangential approaches to the origin. To obtain asymptotics under the normalization $\frac{|x|^N }{x_N}u(x)$, one therefore needs estimates that remain effective near the flat boundary.

For the differential inequality, Hirata~\cite[Theorem~1.1]{Hirata2008} proved that positive superharmonic functions satisfying $0\le -\Delta u\le c u^p$ in a bounded $C^{1,1}$ domain $\Omega$ satisfy the estimate
$$u(x)\le C\,\delta _{\Omega }(x)^{1-N},\qquad 0<p\le \frac{N+1}{N-1},$$
where $\delta_\Omega(x)=\operatorname{dist}(x,\partial\Omega)$. This estimate controls the boundary growth, whereas establishing the existence of a Poisson-normalized limit at a prescribed boundary point requires further analysis.

To study the normalized boundary behavior described above, we use a potential-theoretic representation of the solution. Classical results of Lelong-Ferrand \cite{lelong1949etude}, recalled by Mizuta \cite{mizuta1982boundary},  relate the limit of $\frac{|x|^N}{x_N}u(x)$  to the
atomic mass of the boundary measure at the origin, outside an exceptional set. Mizuta further studied weighted boundary limits and obtained Wiener-type estimates for the corresponding exceptional sets. Studying the related problem at infinity, Aikawa \cite{aikawa1981behavior}  obtained asymptotic estimates for nonnegative superharmonic functions in a half-space outside an exceptional set.

For nonlinear elliptic inequalities, Marcus and V\'eron \cite{MarcusVeron2004} developed a generalized boundary trace theory and, under suitable assumptions, obtained Poisson-kernel  asymptotics in measure with respect to the angular variable. Neither convergence outside an exceptional set nor angular convergence in measure alone yields a limit along every approach to the boundary point. For solutions of \eqref{eq:1.0}, we establish such unrestricted limits under the Poisson-kernel normalization.

 Let $\varphi\in C^\infty(\partial \mathbb R_+^{N})$ be nonnegative and satisfy
\begin{equation}\label{eq:boundary integrability}
\int_{\mathbb R^{N-1}}
\frac{\varphi(y')}{(1+|y'|)^N}\,\mathrm{d}y'<\infty.
\end{equation}
We denote by $H_\varphi$ its Poisson extension to $\mathbb R^N_+$, whose integral formula is recalled in Section~2, and consider
\begin{equation}\label{eq:main}   
\begin{cases}
 0\le -\Delta u\le u^{\frac{N+1}{N-1} }  & \text{in }  \mathbb{R}_+^N , \\
 u= \varphi & \text{on } \partial \mathbb{R}_+^N  \setminus \left \{ 0 \right \}.  
\end{cases}
\end{equation}
Here, $\nu$ stands for  the nonnegative boundary Radon measure in the half-space representation of $u$(see Section~2), and $\omega_N$ denotes the volume of the unit ball in $\mathbb{R}^N$.

The following theorem classifies the behavior at the origin in terms of the normalized remainder $u-H_\varphi$.

\begin{thm}
\label{thm 1.2}
Let $N \ge 3$, and $u\in C^{2}(\mathbb{R}_{+}^{N}  ) \cap C^{0}(\overline{\mathbb{R}}_+^N\setminus \left \{ 0 \right \}  ) $ be a positive solution of \eqref{eq:main}. Then exactly one of the following alternatives holds.

\medskip
\noindent
\textnormal{(i) Removable singularity.}
The function $u$ extends to a $C^{1,\alpha}$ function up to the boundary
in a neighborhood of the origin, for some $\alpha\in(0,1)$, and 
\[
u(0)=\varphi(0).
\]

\medskip \noindent \textnormal{(ii) Poisson-kernel type singularity.} The boundary Radon measure $\nu$ associated with $u$ has a positive mass at the origin, \[ \nu(\{0\})>0, \] and \[ \lim_{\substack{x\to0\\ x\in\mathbb{R}_{+}^{N}}} \frac{|x|^{N}}{x_{N}}\,(u(x)-H_\varphi(x)) = \frac{2}{N\omega_{N}} \nu(\{0\}). \]

\medskip
\noindent
\textnormal{(iii) Critical weak singularity.}
The singularity at the origin is non-removable, the boundary mass at the origin vanishes,
\[
\nu(\{0\})=0,
\]
and
\[
\lim_{\substack{x\to0\\ x\in\mathbb{R}_{+}^{N}}}
\frac{|x|^{N}}{x_{N}}\,(u-H_\varphi)(x)=0.
\]
In this case, moreover,
\[
\liminf_{\substack{x\to0\\ x\in\mathbb{R}_{+}^{N}}}
\frac{|x|^{N}}{x_{N}}\,(u(x)-H_\varphi(x))
\left(\log\frac{1}{|x|}\right)^{\frac{N-1}{2}}
\ge k_{N},
\]
where $k_{N}>0$ is a constant depending only on $N$.
\end{thm}

Taking $\varphi\equiv0$, we have $H_\varphi\equiv0$, and hence recover the classification for homogeneous Dirichlet data. 

The rest of the paper is structured as follows. Section~2 recalls the half-space representation formula and the kernel estimates essential for our analysis. Sections~3--5 are devoted to the case of homogeneous Dirichlet data. In Section 3, we establish a uniform bound under the Poisson-kernel normalization, treating the nontangential and tangential regimes separately. Section~4 shows that the normalized Green potential vanishes at the origin, which yields a local removability criterion. Section~5 derives the logarithmic lower bound by combining a Harnack comparison with a one-dimensional differential inequality. Finally, Section~6 completes the proof of Theorem~\ref{thm 1.2} by subtracting the Poisson extension of the boundary data, thereby reducing the nonhomogeneous problem to the homogeneous setting.

\section{Preliminaries}
In this section, we recall the fundamental solution of the Laplacian, the Green function and the Poisson kernel in the upper half-space, and the associated representation of nonnegative superharmonic functions.
We also record an integrability criterion for Green potentials and the kernel estimates used below.

The fundamental solution of $-\Delta$ with pole at $y$ is
\[
\Gamma_y(x)=C_N|x-y|^{2-N},\qquad
C_N=\frac{1}{N(N-2)\omega_N},
\]
so that $-\Delta\Gamma_y=\delta_y$ in the sense of distributions. For $y=(y',y_N)\in\mathbb R^N_+$, let $\bar y=(y',-y_N)$.
The Dirichlet Green function of $\mathbb R^N_+$ is
\[
G(x,y)=\Gamma_y(x)-\Gamma_{\bar y}(x)
=C_N\bigl(|x-y|^{2-N}-|x-\bar y|^{2-N}\bigr),
\qquad x,y\in\mathbb R^N_+,\quad x\ne y.
\]

For $x\in\mathbb R^N_+$ and $\xi=(\xi',0)\in\partial\mathbb R^N_+$,
the Poisson kernel is
\[
\begin{aligned}
K(x,\xi)
&=-\left.\frac{\partial G(x,y)}{\partial n_y}\right|_{y=\xi}
=\left.\frac{\partial G(x,y)}{\partial y_N}\right|_{y=\xi}\\
&=\frac{2C_N(N-2)x_N}{|x-\xi|^N}
=\frac{2}{N\omega_N}\frac{x_N}{|x-\xi|^N},
\end{aligned}
\]
where $n_y=-e_N$ is the outward unit normal to the half-space. Throughout, $\mathrm{d}\xi$ denotes the $(N-1)$-dimensional Lebesgue measure on $\partial\mathbb R^N_+\simeq\mathbb R^{N-1}$. In particular,
\[
\int_{\partial\mathbb R^N_+}K(x,\xi)\,\mathrm{d}\xi=1,
\qquad x\in\mathbb R^N_+.
\]

It is well known (see \cite{d2025characterization, armitage2012classical, mizuta1982boundary})  that every nonnegative superharmonic
function $u\not\equiv+\infty$ in $\mathbb R^N_+$ admits a unique representation
\begin{equation} \label{eq:representation}
u(x) = h x_N + \int_{\mathbb{R}_{+}^{N}} G(x, y) \, \mathrm{d}\mu(y)+ \int_{\partial  \mathbb{R}_{+}^{N}} K(x, y) \, \mathrm{d}\nu(y) , 
\end{equation}
where $h\geq0$, $\mu$ is the nonnegative Riesz measure of $u$, with $\mu=-\Delta u$ in the sense of distributions, and $\nu$ is a nonnegative Radon measure
on $\partial\mathbb R^N_+$. In particular, if $u\in C^2(\mathbb R^N_+)$, then
\[
\mathrm{d}\mu(y)=(-\Delta u(y))\,\mathrm{d}y.
\]
The boundary measure satisfies
\[
\int_{\partial\mathbb R^N_+}\frac{1}{(1+|\xi|)^N}\,\mathrm{d}\nu(\xi)<\infty.
\]

For the boundary datum $\varphi$ satisfying \eqref{eq:boundary integrability}, we define its Poisson extension  by
\[
H_\varphi(x)=\int_{\partial\mathbb R^N_+}
K(x,\xi)\varphi(\xi)\,\mathrm{d}\xi,
\qquad x\in\mathbb R^N_+.
\]
Condition \eqref{eq:boundary integrability} ensures that this integral is finite. Moreover, $H_\varphi$ is a nonnegative harmonic function in $\mathbb R^N_+$
that extends continuously to the boundary, satisfying
\[
H_\varphi(\xi',0)=\varphi(\xi').
\] 

We next recall the integrability criterion for Green potentials (see \cite[lemma 3]{mizuta1982boundary} ).

\begin{lem} \label{lem:potential}
Let $\mu$ be a nonnegative Radon measure on $  \mathbb{R}_{+}^{N}$. Then its Green potential $$\int_{ \mathbb{R}_{+}^{N}} G(x, y) \, \mathrm{d}\mu(y)$$ is finite for almost every $x \in\mathbb{R}_{+}^{N} $ if and only if
\begin{equation} \label{eq:potential_cond}
\int_{ \mathbb{R}_{+}^{N}} \frac{y_N}{(1 + |y|)^N} \, \mathrm{d}\mu(y) < \infty. 
\end{equation}
\end{lem}

We finally record the following standard estimates for the Green function
(see \cite{mizuta1982boundary, bachar2005estimates}); the last estimate follows from the second.

\begin{prop}\label{prop1}
There exists a constant $C(N) > 0$ such that for all $x, y \in \mathbb{R}^N_+$ with $x\ne y$, the following estimates hold:
\begin{itemize}
    \item[(i)] 
    \begin{equation}\label{eq:Green_est_1}
    \frac{1}{C} \frac{x_N y_N}{|x - y|^{N-2} |x - \bar{y}|^2} \le G(x, y) \le C \frac{x_N y_N}{|x - y|^{N-2} |x - \bar{y}|^2}.
    \end{equation}
    
    \item[(ii)] 
    \begin{equation}\label{eq:Green_est_2}
    \frac{1}{C} |x - y|^{2-N} \min\left\{1, \frac{x_N y_N}{|x - y|^2}\right\} \le G(x, y) \le C|x - y|^{2-N} \min\left\{1, \frac{x_N y_N}{|x - y|^2}\right\}.
    \end{equation}
    
    \item[(iii)] 
    \begin{equation}\label{eq:Green_est_3}
    G(x, y) \le C|x - y|^{2-N} \min\left\{1, \frac{y_N}{|x - y|}\right\} .
    \end{equation}
\end{itemize}
\end{prop}
\begin{proof}
Estimates (i) and (ii) are standard. We prove only (iii).

Set $r=|x-y|$. If $y_N\geq r$, the conclusion follows
immediately from (ii). If $y_N<r$, then
$x_N\leq y_N+r<2r$, and hence, by (ii),
\[
G(x,y)
\leq C r^{2-N}\frac{x_Ny_N}{r^2}
\leq 2C r^{2-N}\frac{y_N}{r}.
\]
Thus (iii) follows after adjusting the constant.
\end{proof}

\begin{rmk}
By the symmetry $G(x,y)=G(y,x)$, estimate
\eqref{eq:Green_est_3} also holds with $y_N$ replaced by $x_N$. The conclusion of Lemma~\ref{lem:potential} cannot, in general, be strengthened to finiteness at every point:
if $\mu=\delta_{y_0}$ with $y_0\in\mathbb R^N_+$, then
\eqref{eq:potential_cond} holds, but
\[
\int_{\mathbb R^N_+}G(y_0,y)\,d\mu(y)=+\infty.
\]
\end{rmk}

\section{Uniform boundedness of $\frac{u(x)\left | x \right |^{N}}{x_{N} }$}
In this section, we consider the homogeneous Dirichlet problem and establish a uniform bound for $\frac{u(x)|x|^N}{x_N}$ near the origin. 
\begin{thm} \label{thm:main_bound}
Under the hypotheses of Theorem~\ref{thm 1.2} with $\varphi \equiv 0$, as $x \to 0$ in $\mathbb{R}^N_+$, the following asymptotic estimate holds
\begin{equation}\label{eq:uniform}
    u(x) = O\!\left(\frac{x_N}{|x|^N}\right).
\end{equation}
\end{thm}
\begin{proof}
 Since $u$ is positive and superharmonic in $\mathbb{R}_+^N$, it admits the representation \eqref{eq:representation}. Moreover, $u$ extends continuously to
$\partial\mathbb{R}_+^N\setminus\{0\}$ and vanishes there. The boundary trace property of the representation therefore yields $\operatorname{supp}\nu\subset\{0\}$, so that $\nu=\nu(\{0\})\delta_0$. Thus \eqref{eq:representation} becomes 
\begin{equation}\label{eq:1.5 solution}
    u(x) = h x_N + \nu(\{0\})\frac{2}{N\omega_N}\frac{x_N}{|x|^N} + \int_{\mathbb{R}^N_+} G(x, y) \, \mathrm{d}\mu(y).
\end{equation}
where $h\ge0$ and $\mathrm{d}\mu (y)=-\Delta u(y)\,\mathrm{d}y.$

Suppose, to the contrary, that there exists a sequence $\{x_k\}_{k=1}^\infty \subset \mathbb{R}^N_+ \cap B_{1/2}(0) $, with $x_k \to 0$, such that
\begin{equation} \label{eq:contradiction_limit}
    \lim_{k\to\infty} \frac{|x_k|^N}{x_{k,N}} u(x_k) = \infty,
\end{equation}
where $x_{k,N}$ denotes the $N$-th coordinate of $x_k$.

Set $ m_k= \frac{x_{k,N}} {|x_k|}\in (0, 1]$. After passing to a subsequence, either $m_k\geq\varepsilon_0>0$ for all $k$, or $m_k\to0$. We treat these two cases separately.

\noindent \textbf{Case 1: $m_k\geq\varepsilon_0>0$.} 
The sequence lies in the fixed nontangential cone
$\{x\in\mathbb R^N_+:x_N\geq\varepsilon_0|x|\}$.
Set
\[
r_k=\frac{x_{k,N}}4=\frac{m_k|x_k|}4.
\]
Then $B_{2r_k}(x_k)\Subset\mathbb R^N_+$.
Throughout this case, $C$ denotes a positive constant independent of $k$,
which may depend on $N$, $\varepsilon_0$, and the fixed solution $u$.
Its value may change from line to line. We write $B_R=B_R(0)$.

We first estimate the contribution to the Green potential from outside $B_{2r_k}(x_k)$. By Proposition~\ref{prop1} and the integrability condition \eqref{eq:potential_cond},
\begin{equation}\label{eq:ine 1}
\begin{aligned}
    \int_{(B_2(0) \cap\mathbb{R}^N_+) \setminus B_{2r_k}(x_k)} G(x_k, y) \, \mathrm{d}\mu(y)
    &\le C x_{k,N}\int_{(B_2(0) \cap\mathbb{R}^N_+) \setminus B_{2r_k}(x_k)}  \frac{y_N }{|x_k - y|^N} \, \mathrm{d}\mu(y)\\ 
    &\le C \left(\frac{2}{m_k}\right)^N
    \frac{ x_{k,N}}{|x_k|^N} 
    \int_{(B_2(0) \cap\mathbb{R}^N_+)} y_N \,\mathrm{d}\mu(y) \\
    &\le C \frac{x_{k,N}}{|x_k|^N}.
\end{aligned}
\end{equation}
For $y\in \mathbb{R}^N_+ \setminus B_2(0)$ and sufficiently large $k$, $|y-x_k|\ge |y|/2\geq(1+|y|)/4$. Hence, 
\begin{equation}\label{eq:ine 2}
\begin{aligned}
    \int_{\mathbb{R}^N_+ \setminus B_2(0)} G(x_k, y) \, \mathrm{d}\mu(y)
    &\le Cx_{k,N} \int_{\mathbb{R}^N_+ \setminus B_2(0)} \frac{y_N }{|x_k - y|^N} \, \mathrm{d}\mu(y) \\
    &\le C x_{k,N}\int_{\mathbb{R}^N_+ \setminus B_2(0)} \frac{y_N }{(1+|y|)^N} \, \mathrm{d}\mu(y) \\
    &\le C x_{k,N} \\
    &\le C \frac{x_{k,N}}{|x_k|^N}.
\end{aligned}
\end{equation}
Combining these estimates with \eqref{eq:1.5 solution}, we obtain
\begin{equation} \label{eq:u_upper}
    u(x_k) \le C \frac{x_{k,N}}{|x_k|^N} + \int_{ B_{2r_k}(x_k)} G(x_k, y) \, \mathrm{d}\mu(y).
\end{equation}
It follows from \eqref{eq:contradiction_limit} that
\begin{equation} \label{eq:local_blowup}
    \lim_{k\to\infty} \frac{|x_k|^N}{x_{k,N}} \int_{ B_{2r_k}(x_k)} G(x_k, y) \, \mathrm{d}\mu(y) = \infty.
\end{equation}

The same decomposition yields an estimate throughout $B_{r_k}(x_k)$.
Indeed, if $x\in B_{r_k}(x_k)$ and $y\notin B_{2r_k}(x_k)$, then
$|x-y|\geq\frac12|x_k-y|$ and $x_N\leq\frac54x_{k,N}$.
Moreover, $|x|\geq\frac34|x_k|$. Thus
\begin{equation}\label{eq:local u 1}
    u(x) \le C\frac{x_{k,N}}{|x_k|^N} + \int_{B_{2r_k}(x_k)} G(x, y) \, \mathrm{d}\mu(y),\qquad x\in B_{r_k}(x_k). 
\end{equation}

 We now rescale about $x_k$. Set $y=x_k+r_k\zeta$ and define
\[
f_k(\zeta)=-r_k^N\Delta u(x_k+r_k\zeta),
\qquad
g_k(\zeta)=r_kf_k(\zeta),
\qquad \zeta\in B_2.
\]
Since $x_{k,N}=4r_k$, the explicit formula for $G$ yields
\[
\begin{aligned}
&\frac{|x_k|^N}{x_{k,N}}
\int_{B_{2r_k}(x_k)}G(x_k,y)\,d\mu(y)\\
&\qquad=
\frac{C_N4^{N-1}}{m_k^N}
\int_{B_2}
\left(
\frac{1}{|\zeta|^{N-2}}
-\frac{1}{|\zeta+8e_N|^{N-2}}
\right)g_k(\zeta)\,d\zeta,
\end{aligned}
\]
where $e_N=(0,\ldots,0,1)$.
Since $\varepsilon_0\leq m_k\leq1$, it follows from
\eqref{eq:local_blowup} that
\begin{equation}
\label{eq:scale contradiction}
    \lim_{k\to\infty}  \int_{B_2} g_k(\zeta) \left( \frac{1}{|\zeta|^{N-2}} - \frac{1}{|8e_N + \zeta|^{N-2}} \right) \mathrm{d}\zeta = \infty.
\end{equation}

Since $y_N\geq2r_k$ on $B_{2r_k}(x_k)$, we have
\[
0\leq\int_{B_2}g_k(\zeta)\,d\zeta
=r_k\mu(B_{2r_k}(x_k))
\leq\frac12\int_{B_{2r_k}(x_k)}y_N\,d\mu(y).
\]
By \eqref{eq:potential_cond} and
$B_{2r_k}(x_k)\subset B_{\frac{3|x_k|}{2}}$, it follows that
\begin{equation}
\label{eq:g_k limit}
    \lim_{k\to\infty} \int_{B_2} g_k(\zeta) \, \mathrm{d}\zeta =\lim_{k\to\infty}r_{k}\mu(B_{2r_k}(x_k))= 0.
\end{equation}

Moreover, using $-\Delta u\leq u^{\frac{N+1}{N-1}}$
and \eqref{eq:local u 1}, we obtain, for $\xi\in B_1$,
\begin{equation}\label{eq:g_k upper}
\begin{aligned}
g_k(\xi)^{\frac{N-1}{N+1}}
&\leq r_k^{N-1}u(x_k+r_k\xi)\\
&\leq m+C_N\int_{B_2}
\left(
\frac{1}{|\zeta-\xi|^{N-2}}
-\frac{1}{|\zeta-\xi+(8+2\xi_N)e_N|^{N-2}}
\right)g_k(\zeta)\,d\zeta,
\end{aligned}
\end{equation}
where $m>0$ is independent of $k$. 

Define 
\begin{equation}
\label{eq:U_k function}
    U_k(\xi) = m + C_N \int_{B_2}\left( \frac{1}{|\zeta - \xi|^{N-2}} - \frac{1}{|\zeta - \xi + (8+2\xi_N)e_N|^{N-2}} \right) g_k(\zeta) \, \mathrm{d}\zeta,\qquad \xi\in B_1.
\end{equation}
Increasing $m$ if necessary, we may assume that $m\ge 1$.

By the nonnegativity of the kernel and
\eqref{eq:g_k upper}, we have
\begin{equation}
\label{eq:Delta U_k}
  U_k\geq1,\qquad -\Delta U_{k} =g_{k}\leq U_k^{\frac{N+1}{N-1}},\quad \text{in } B_{1}, 
\end{equation}
where the equality holds in the distributional sense,
since the reflected term is harmonic in $B_1$.
Moreover, the continuity of $g_k$ implies
$U_k\in W^{2,q}_{\mathrm{loc}}(B_1)$ for every $1<q<\infty$, which justifies the integrations by parts below.

We next derive the local estimate used in the iteration. Fix $0< R\le \frac{1}{2} $  and $\lambda>1$.
Choose $\phi \in C_{0}^{\infty } (B_{2R} )$ such that  $0\le\phi \leq1$, $\phi =1$ on $B_R$,
$|\nabla\phi |\le \frac{C}{R}$, and $|\Delta\phi |\le \frac{C}{R^2} $. Testing $-\Delta U_k=g_k$ with
$U_k^{\lambda-1}\phi^2$ and integrating by parts, we obtain
\begin{displaymath}
    \begin{aligned}
        \int_{B_{2R} } (-\Delta U_{k} ) U_{k}^{\lambda -1}\phi ^{2}
        & = \int_{B_{2R} } (\nabla  U_{k} ) \nabla (U_{k}^{\lambda -1}\phi ^{2})\\
        &=(\lambda -1) \int_{B_{2R} }\left | \nabla  U_{k} \right |^{2} U_{k}^{\lambda -2}\phi ^{2}+\frac{1}{\lambda }\int_{B_{2R} } \nabla  U_{k}^{\lambda }  \nabla (\phi ^{2} )  \\
        &=\frac{4(\lambda -1)}{\lambda ^{2} } \int_{B_{2R} }\left | \nabla U_{k} ^{\frac{\lambda }{2} }  \right |^{2} \phi ^{2}-\frac{1}{\lambda }\int _{B_{2R} } U_{k}^{\lambda } \Delta  (\phi ^{2})\\
        &=\frac{4(\lambda -1)}{\lambda ^{2} } \left [ \int_{B_{2R} }\left | \nabla( U_{k} ^{\frac{\lambda }{2} }\phi )  \right |^{2} -\int_{B_{2R} }  U_{k}^{\lambda } \left | \nabla \phi  \right |^{2}-\frac{1}{2}\int_{B_{2R} } \nabla U_{k}^{\lambda }\nabla (\phi ^{2}) \right ]\\
        &\quad-\frac{1}{\lambda }\int _{B_{2R} } U_{k}^{\lambda } \Delta  (\phi ^{2})\\
        &=\frac{4(\lambda -1)}{\lambda ^{2} }  \int_{B_{2R} }\left | \nabla( U_{k} ^{\frac{\lambda }{2} }\phi )  \right |^{2} -\frac{4(\lambda -1)}{\lambda ^{2} } \int_{B_{2R} }  U_{k}^{\lambda } \left | \nabla \phi  \right |^{2}\\
        &\quad+\frac{\lambda -2}{\lambda ^{2} }\int_{B_{2R} } U_{k}^{\lambda }\Delta (\phi ^{2}).  
    \end{aligned}
\end{displaymath}
Applying the Sobolev inequality to
$U_k^{\lambda/2}\phi$ and using the bounds on the cutoff, we obtain
\begin{equation}\label{eq:right}
\begin{aligned}
     \int_{B_{2R} } (-\Delta U_{k} )U_{k}^{\lambda -1}\phi ^{2}
      &\ge C_1(N,\lambda)\left \| U_{k}^{\lambda } \phi ^{2}  \right \| _{\frac{N}{N-2} } -C_2(N,R,\lambda)\int_{B_{2R} }U_{k}^{\lambda }\\
      &\ge C_3(N,R,\lambda)\left \| U_{k}^{\lambda } \phi ^{2}  \right \| _{\frac{N+1}{N-1} } -C_2(N,R,\lambda)\int_{B_{2R} }U_{k}^{\lambda }.
\end{aligned}
\end{equation}
where the constants are positive and independent of $k$.

On the other hand, since $U_k\ge 1$ and $0\le g_k\le U_k^{\frac{N+1}{N-1}}$, 
\begin{displaymath}
    \begin{aligned}
        \int_{B_{2R} }( \frac{-\Delta U_{k}}{U_{k}})^ {\frac{N+1}{2} } =\int_{B_{2R} }-\Delta U_{k}( \frac{-\Delta U_{k}}{U_{k}^{\frac{N+1}{N-1} } })^ {\frac{N-1}{2} }
        \le\int_{B_{2R} }g_{k}.
    \end{aligned}
\end{displaymath}
H\"older's inequality therefore gives
 \begin{equation}\label{eq:left}
     \begin{aligned}
        \int_{B_{2R} } (-\Delta U_{k} )U_{k}^{\lambda -1}\phi ^{2}&=\int_{B_{2R} } \frac{-\Delta U_{k}}{U_{k}} U_{k}^{\lambda }\phi ^{2} \\
        &\le \left \| \frac{-\Delta U_{k}}{U_{k}} \right \|_{\frac{N+1}{2} }\left \|  U_{k}^{\lambda }\phi ^{2} \right \|_{\frac{N+1}{N-1} }   \\
        &\le (\int_{B_{2R} } g_{k})^{\frac{2}{N+1} } \left \|  U_{k}^{\lambda }\phi ^{2} \right \|_{\frac{N+1}{N-1} }. 
     \end{aligned}
 \end{equation}
 
By \eqref{eq:g_k limit}, the coefficient on the
right-hand side tends to zero. For each fixed $R$ and $\lambda$, combining \eqref{eq:left} and \eqref{eq:right}
and absorbing this term yields, for sufficiently large $k$,
\begin{equation}
    \label{eq:miteration}
    \int_{B_{R} }U_{k}^{\lambda \frac{(N+1)}{N-1} } \le C(N,R,\lambda) (\int_{B_{2R} }U_{k}^{\lambda })^{\frac{(N+1)}{N-1} }. 
\end{equation}

We now apply \eqref{eq:miteration} finitely many times.
Set
$$\lambda _{j} =\frac{N-1}{N-2}\left [ \frac{N+1}{N-1} \right ]^{j}, \qquad j\ge 0.$$
We first establish the initial bound.
By the definition of $U_k$ and the nonnegativity of the kernel,
\[
0\leq U_k(\xi)-m
\leq C_N\int_{B_2}
\frac{g_k(\zeta)}{|\zeta-\xi|^{N-2}}\,d\zeta,
\qquad \xi\in B_1.
\]
Since $1<\lambda_0<N/(N-2)$, Minkowski's inequality gives
\[
\|U_k-m\|_{L^{\lambda_0}(B_1)}
\leq C\int_{B_2}g_k(\zeta)\,d\zeta.
\]
Indeed,
\[
\sup_{\zeta\in B_2}
\int_{B_1}|\zeta-\xi|^{(2-N)\lambda_0}\,d\xi
\leq
\int_{B_3}|\eta|^{(2-N)\lambda_0}\,d\eta
<\infty.
\]
Consequently, \eqref{eq:g_k limit} implies
\begin{equation}\label{eq:miteration upper}
\lim_{k\to\infty}\int_{B_1}U_k^{\lambda_0}\,d\xi
=\omega _{N}m^{\lambda_0}<\infty.
\end{equation}

Let $l :=\min\left \{ j\ge 0 :\lambda _{j} > \frac{N}{2} \right \} $. Starting from the initial bound at exponent $\lambda_0$ and applying \eqref{eq:miteration}  successively on nested balls, we obtain
\[
\sup_k
\int_{B_{2^{-j}}}
U_k^{\lambda_j}\,\mathrm{d}\xi
<\infty\qquad j=0,\ldots,l+1 .
\]
Since only finitely many steps are required, the estimates hold simultaneously for all sufficiently large $k$; the remaining finitely many indices can be included by enlarging the bounds.

In particular,
\begin{equation}\label{eq:Uk-final-integrability}
\sup_k
\int_{B_{2^{-(l+1)}}}
U_k^{\lambda_{l+1}}\,\mathrm{d}\xi
<\infty.
\end{equation}
By \eqref{eq:Delta U_k}, we derive
$$\sup _{k }\int_{B_{\frac{1}{2^{l+1} } } }g_{k}^{\lambda _{l} }\,\mathrm{d}\xi<  \infty .$$

Since $\lambda_l>N/2$, its conjugate exponent
$\lambda_l'=\lambda_l/(\lambda_l-1)$ satisfies
$(N-2)\lambda_l'<N$. Hence 
\[
\int_{B_{\frac1{2^{l+1}}}}
|\zeta|^{(2-N)\lambda_l'}\,d\zeta<\infty.
\]
H\"older's inequality therefore yields,
\[
\begin{aligned}
&\limsup _{k \to \infty }\int_{B_{\frac1{2^{l+1}}}}
g_k(\zeta)
\left(
\frac1{|\zeta|^{N-2}}
-\frac1{|8e_N+\zeta|^{N-2}}
\right)\,d\zeta\\
&\qquad\le\limsup _{k \to \infty }
\int_{B_{\frac1{2^{l+1}}}}
\frac{g_k(\zeta)}{|\zeta|^{N-2}}\,d\zeta\\
&\qquad\leq\limsup _{k \to \infty }
\left(
\int_{B_{\frac1{2^{l+1}}}}
g_k^{\lambda_l}\,d\zeta
\right)^{1/\lambda_l}
\left(
\int_{B_{\frac1{2^{l+1}}}}
|\zeta|^{(2-N)\lambda_l'}\,d\zeta
\right)^{1/\lambda_l'}
< \infty.
\end{aligned}
\]
On $B_2\setminus B_{\frac1{2^{l+1}}}$, the kernel is bounded, and thus
\[
\begin{aligned}
0&\le
\int_{B_2\setminus B_{\frac1{2^{l+1}}}}
g_k(\zeta)
\left(
\frac1{|\zeta|^{N-2}}
-\frac1{|8e_N+\zeta|^{N-2}}
\right)\,d\zeta\\
&\le
2^{(l+1)(N-2)}\int_{B_2}g_k(\zeta)\,d\zeta.
\end{aligned}
\]
It follows from \eqref{eq:g_k limit} that
\[
\lim_{k\to\infty}
\int_{B_2\setminus B_{\frac1{2^{l+1}}}}
g_k(\zeta)
\left(
\frac1{|\zeta|^{N-2}}
-\frac1{|8e_N+\zeta|^{N-2}}
\right)\,d\zeta=0.
\]
Combining the two estimates, we conclude that
\begin{equation}
    \label{eq:sup ext}
    \limsup_{k \to \infty } \int_{B_{2} }g_{k}(\zeta )(\frac{1}{\left | \zeta  \right |^{N-2} } -\frac{1}{\left | 8e_{N} +\zeta  \right |^{N-2} })\mathrm{d}\zeta<\infty
\end{equation}
This contradicts \eqref{eq:scale contradiction}, thereby excluding Case~1.

\noindent \textbf{Case 2: $\lim_{k\to\infty}m_k=0$.} 
Let $\tilde{x}_k = (x_{k,1}, \dots, x_{k,N-1}, 0)$ be the orthogonal projection of $x_k$ onto
$\partial\mathbb R^N_+$. Therefore,
\[
\lim_{k\to\infty}\frac{|\widetilde{x}_k|}{|x_k|}
=\lim_{k\to\infty}\sqrt{1-m_k^2}=1.
\]
Set $ r_k = \frac{|\tilde{x}_k|}{4}$ and introduce the rescaled coordinates
$$y = \tilde{x}_k + r_k \xi, \qquad x = \tilde{x}_k + r_k \zeta.$$
Define
\[
\quad f_k(\xi) = -r_k^N \Delta_x u(\tilde{x}_k + r_k \xi), \qquad g_k(\xi) = r_k f_k(\xi), \qquad \xi\in B_2^+.
\]

By \eqref{eq:potential_cond} and the measure $y_N\,\mathrm{d}\mu(y)$ has finite mass near
the origin.  Since
$B_{2r_k}^+(\tilde x_k)\subset B_{3|\tilde x_k|/2}(0)$,
a change of variables gives
\begin{equation} \label{eq:new g_k limit}
\lim_{k\to\infty} \int_{B_2^+} g_k(\xi) \xi_N \, \mathrm{d}\xi =\lim_{k\to\infty}
\int_{B_{2r_k}^+(\tilde x_k)}y_N\,\mathrm{d}\mu(y)= 0.
\end{equation}

Using the same localization argument as in Case~1,
we estimate the contribution from
$\mathbb R^N_+\setminus B_{2r_k}^+(\tilde x_k)$.
The contradiction assumption \eqref{eq:contradiction_limit}, together with the
Green function estimates, then yields
\begin{equation} \label{eq:new local blow up}
\lim_{k\to\infty}\int_{B_2^+} \frac{g_k(\xi)\xi_N}{|\vec{a}_k - \xi|^{N-2} |\vec{a}_k - \bar{\xi}|^2} \, \mathrm{d}\xi = \infty,
\end{equation}
where $$\vec{a}_k =\frac{x_k-\tilde{x}_k}{r_k}= (0, \dots, 0, \frac{4 x_{k,N}}{|\tilde{x}_k|}),\qquad \lim_{k\to\infty} |\vec{a}_k| = 0.$$

For $x\in B_{r_k}^+(\tilde x_k)$, we have
$B_{\frac{|x|}{8}}^+(x)\subset B_{2r_k}^+(\tilde x_k)$. Applying the local potential estimate and rescaling, we obtain
\begin{equation} \label{eq:new g_k upper}
g_k(\zeta)^{\frac{N-1}{N+1}} \leq m \zeta_N + C_N \int_{B_2^+} g_k(\xi) \Big( \frac{1}{|\zeta - \xi|^{N-2}} - \frac{1}{|\zeta - \bar{\xi}|^{N-2}} \Big) \, \mathrm{d}\xi,\qquad \zeta\in B_1^+.
\end{equation}
where $m >0$ is independent of k.

Define 
\begin{equation} \label{eq:new U_k}
U_k = m \zeta_N + C_N \int_{B_2^+} g_k(\xi) \Big( \frac{1}{|\zeta - \xi|^{N-2}} - \frac{1}{|\zeta - \bar{\xi}|^{N-2}} \Big) \, \mathrm{d}\xi,
\end{equation}
Then, 
\begin{equation}
\label{eq:Delta U_k 2}
  -\Delta U_{k} =g_{k},\quad \text{in } B_{1}^+,
\end{equation}
in the distributional sense. Moreover, \eqref{eq:new g_k upper} implies $$0\le -\Delta U_{k}\le U_{k}^{\frac{N+1}{N-1}},\quad \text{in } B_{1}^+. $$

We next establish a weighted Moser iteration estimate. Fix $0<R\le\frac{1}{2} $ and $1 < \lambda$, and choose
$\phi\in C_0^\infty(B_{2R})$ such that
$0\le\phi\leq1$ and $\phi=1$ on $B_R$.

Testing \eqref{eq:Delta U_k 2} against $U_k^{\lambda-1}\phi^2\zeta_N$ and integrating by parts, we obtain
 \begin{align*}
\int_{B_{2R}^+}
(-\Delta U_k)U_k^{\lambda-1}\phi^2\zeta_N\,\mathrm{d}\zeta&=
(\lambda-1)\int_{B_{2R}^+}
U_k^{\lambda-2}|\nabla U_k|^2\phi^2\zeta_N\,\mathrm{d}\zeta
+\frac{1}{\lambda}\int_{B_{2R}^+}\nabla(U_k^\lambda)\cdot
\nabla(\phi^2\zeta_N)\,\mathrm{d}\zeta\\
&=
\frac{4(\lambda-1)}{\lambda^2}
\int_{B_{2R}^+}
\left|\nabla(U_k^{\lambda/2})\right|^2
\phi^2\zeta_N\,\mathrm{d}\zeta
-\frac1\lambda\int_{B_{2R}^+}
U_k^\lambda\Delta(\phi^2)\zeta_N\,\mathrm{d}\zeta\\
&\qquad
-\frac2\lambda\int_{B_{2R}^+}
U_k^\lambda\nabla\zeta_N\cdot\nabla(\phi^2)\,\mathrm{d}\zeta.
\end{align*}
Expanding $\nabla(U_k^{\lambda/2}\phi)$ and rearranging
the terms, we obtain
\begin{equation}\label{eq:literation left}
\begin{aligned}
\int_{B_{2R}^+} -\Delta U_k U_k^{\lambda-1} \phi^2 \zeta_N \, \mathrm{d}\zeta 
&= \frac{4(\lambda-1)}{\lambda^2} \int_{B_{2R}^+} \left[ \left| \nabla (U_k^{\frac{\lambda}{2}} \phi) \right|^2 - U_k^\lambda |\nabla \phi|^2 - \frac{1}{2} \nabla U_k^\lambda \nabla (\phi^2 )\right] \zeta_N \,\mathrm{d}\zeta \\
&\quad - \frac{1}{\lambda} \int_{B_{2R}^+} U_k^\lambda \Delta( \phi^2 )\zeta_N \,\mathrm{d}\zeta - \frac{2}{\lambda}\int_{B_{2R}^+} U_k^\lambda \nabla \zeta_N \nabla (\phi^2)\, \mathrm{d}\zeta \\
&= \frac{4(\lambda-1)}{\lambda^2} \int_{B_{2R}^+} \left| \nabla (U_k^{\frac{\lambda}{2}} \phi) \right|^2 \zeta_N\,\mathrm{d}\zeta  - \frac{4(\lambda-1)}{\lambda^2} \int_{B_{2R}^+} U_k^\lambda |\nabla \phi|^2 \zeta_N \,\mathrm{d}\zeta \\
&\quad + \frac{\lambda-2}{\lambda^2} \int _{B_{2R}^+}U_k^\lambda \Delta (\phi^2 )\zeta_N\,\mathrm{d}\zeta  - \frac{2}{\lambda^2} \int_{B_{2R}^+} U_k^\lambda \nabla \zeta_N \nabla (\phi^2)\,\mathrm{d}\zeta .
\end{aligned}
\end{equation}

To estimate the first term on the right-hand side, we use the following weighted Sobolev inequality, which is the case $n=N$, $a=1$, and $p=2$ of
\cite[Proposition~1.1]{NguyenWeightedSobolev}, with the Euclidean norm.

\begin{lem}\label{lem:weighted-sobolev}
Let $N\geq 3$. There exists a constant $S_N>0$, depending only
on $N$, such that
\[
\left(
    \int_{\mathbb{R}_+^N}
    |F(\zeta)|^{\frac{2(N+1)}{N-1}}
    \zeta_N\,\mathrm{d}\zeta
\right)^{\frac{N-1}{N+1}}
\leq
S_N
\int_{\mathbb{R}_+^N}
|\nabla F(\zeta)|^2\zeta_N\,\mathrm{d}\zeta
\]
for every
$F\in\dot W^{1,2}(\mathbb{R}_+^N,\zeta_N)$.
Here $\dot W^{1,2}(\mathbb{R}_+^N,\zeta_N)$ denotes the space
of locally integrable functions whose distributional gradients
belong to $L^2(\mathbb{R}_+^N,\zeta_N\,\mathrm{d}\zeta)$ and whose
superlevel sets satisfy
\[
\int_{\{\zeta\in\mathbb{R}_+^N:\,|F(\zeta)|>\tau\}}
\zeta_N\,\mathrm{d}\zeta <\infty,
\qquad\text{for every }\tau>0.
\]
\end{lem}

\begin{cla}\label{cla: sobolev condition}
The function $F_k=U_k^{\lambda/2}\phi$, extended by zero
outside $B_{2R}^+$, belongs to
$\dot W^{1,2}(\mathbb R^N_+,\zeta_N)$.
\end{cla}
\begin{proof}
Since $|\widetilde x_k+r_k\xi| \geq |\widetilde x_k|-2r_k =\frac{|\widetilde x_k|}{2}>0$, the compact set $K_k:=\left\{ \widetilde x_k+r_k\xi:\xi\in\overline{B_2^+}
\right\}$ does not contain the origin. Consequently, the continuity of $u$ on
$\overline{\mathbb{R}_+^N}\setminus\{0\}$ yields $A_k:=\max_{\overline{K_k}}u<\infty$. The inequality $0\leq-\Delta u\leq u^{(N+1)/(N-1)}$ gives
\[
0\leq g_k(\xi)
\leq r_k^{N+1}A_k^{\frac{N+1}{N-1}},
\qquad\text{for }\xi\in B_2^+.
\]
Consequently, for each fixed $k$, 
\[
M_k:=\|g_k\|_{L^\infty(B_2^+)}<\infty.
\]

By the definition of $U_k$, we have $U_k(\zeta)\geq m\zeta_N$.
Moreover, the explicit formula for the Green function gives
$$|\nabla_\zeta G(\zeta,\xi)|\leq C(N)\left(|\zeta-\xi|^{1-N}+|\zeta-\bar\xi|^{1-N} \right).$$
Since $g_k$ is bounded on $B_2^+$ and these kernels are
locally integrable, the Green potential has continuous
first derivatives locally up to the flat boundary, with
\[
\sup_{\zeta\in B_1^+}|\nabla U_k(\zeta)|
\leq m+C(N)M_k<\infty.
\]
Since $U_k(\zeta',0)=0$, integration along vertical segments then yields a constant $C_k>0$ such that
\[
m\zeta_N\leq U_k(\zeta)\leq C_k\zeta_N,
\qquad
|\nabla U_k(\zeta)|\leq C_k,
\qquad\text{for }\zeta\in B_1^+.
\]
The constant $C_k$ may depend on $k$.
These bounds also justify the preceding integrations by
parts by first restricting to $\zeta_N>\varepsilon$
and then letting $\varepsilon\to 0$.

Define 
\[
F_k(\zeta)
=
\begin{cases}
U_k(\zeta)^{\lambda/2}\phi(\zeta),
    & \zeta\in B_{2R}^+,\\
0,
    & \zeta\in\mathbb{R}_+^N\setminus B_{2R}^+.
\end{cases}
\]
Since $\varphi$ vanishes near the spherical boundary,
the distributional gradient of $F_k$ is
\[
\nabla F_k
=
\frac{\lambda}{2}
U_k^{\lambda/2-1}\phi\nabla U_k
+
U_k^{\lambda/2}\nabla\phi
\qquad\text{in }B_{2R}^+,
\]
and $\nabla F_k=0$ outside $B_{2R}^+$.

For every $\tau>0$,
\[
\int_{\{|F_k|>\tau\}}\zeta_N\,\mathrm{d}\zeta
\leq
\int_{B_{2R}^+}\zeta_N\,\mathrm{d}\zeta
<\infty.
\]
Furthermore, the preceding bounds imply
\[
\begin{aligned}
\zeta_N|\nabla F_k|^2
&\leq
\frac{\lambda^2}{2}
\zeta_NU_k^{\lambda-2}\phi^2|\nabla U_k|^2
+
2\zeta_NU_k^\lambda|\nabla\phi|^2\\
&\leq
C_{k,\lambda,\phi}
\left(\zeta_N^{\lambda-1}+\zeta_N^{\lambda+1}\right).
\end{aligned}
\]
For $1<\lambda<2$, we estimate $U_k^{\lambda-2}$ using
the lower bound $U_k\geq m\zeta_N$; for $\lambda\geq2$,
we use the upper bound $U_k\leq C_k\zeta_N$.
Since 
\[
\int_0^{2R}
\left(\zeta_N^{\lambda-1}+\zeta_N^{\lambda+1}\right)\,\mathrm{d}\zeta_N
<\infty,
\]
we obtain
\[
\int_{\mathbb{R}_+^N}
|\nabla F_k|^2\zeta_N\,\mathrm{d}\zeta<\infty.
\]
Thus,
\[
F_k\in\dot W^{1,2}(\mathbb{R}_+^N,\zeta_N).
\]
\end{proof}
Applying Lemma~\ref{lem:weighted-sobolev} to $F_k$, we obtain
\[
\int_{B_{2R}^+}
\left|\nabla\left(U_k^{\lambda/2}\phi\right)\right|^2
\zeta_N\,\mathrm{d}\zeta
\geq
S_N^{-1}
\left(
    \int_{B_{2R}^+}
    \left(U_k^\lambda\phi^2\right)^{\frac{N+1}{N-1}}
    \zeta_N\,\mathrm{d}\zeta
\right)^{\frac{N-1}{N+1}}.
\]
The constant $S_N^{-1}$ depends only on $N$ and is
independent of $k$, $\lambda$, $R$, and $\phi$.

To estimate the remaining terms in \eqref{eq:literation left},  choose
\[
\phi(\zeta)=h\left(\frac{|\zeta|}{R}\right),
\]
where $h\in C_0^\infty([0,2))$ satisfies
$0\leq h\leq1$ and $h=1$ on $[0,1]$. 
Then
\[
\left|\nabla\zeta_N\cdot\nabla(\phi^2)\right|
=
\left|
\frac{2}{R}
h\left(\frac{|\zeta|}{R}\right)
h'\left(\frac{|\zeta|}{R}\right)
\frac{\zeta_N}{|\zeta|}
\right|
\leq\frac{C}{R^2}\zeta_N.
\]
Combining these estimates with \eqref{eq:literation left}, we conclude that
\begin{equation} \label{eq:38}
\int_{B_{2R}^+} -\Delta U_k U_k^{\lambda-1} \phi^2 \zeta_N \, \mathrm{d}\zeta \ge \frac{4(\lambda-1)}{\lambda^2S_N} \left( \int_{B_{2R}^+} (U_k^\lambda \phi^2)^{\frac{N+1}{N-1}} \zeta_N \, \mathrm{d}\zeta\right)^{\frac{N-1}{N+1}} - \frac{C}{R^2}\int_{B_{2R}^+} U_k^\lambda \zeta_N\, \mathrm{d}\zeta.
\end{equation}
where $C$ is independent of $k$ and $R$.

On the other hand, H\" older's inequality with respect to
the measure $\zeta_N\,\mathrm{d}\zeta$ gives
\begin{align*}
\int_{B_{2R}^+} -\Delta U_k U_k^{\lambda-1} \phi^2 \zeta_N \, \mathrm{d}\zeta 
&= \int_{B_{2R}^+} \frac{-\Delta U_k}{U_k} U_k^\lambda \phi^2 \zeta_N \, \mathrm{d}\zeta \\
&\leq \left( \int_{B_{2R}^+} \left( \frac{-\Delta U_k}{U_k} \right)^{\frac{N+1}{2}} \zeta_N \, \mathrm{d}\zeta \right)^{\frac{2}{N+1}} \left( \int_{B_{2R}^+} (U_k^\lambda \phi^2)^{\frac{N+1}{N-1}} \zeta_N\, \mathrm{d}\zeta\right)^{\frac{N-1}{N+1}}.
\end{align*}
Since $-\Delta U_k=g_k\leq U_k^{(N+1)/(N-1)}$, we have
\[
\int_{B_{2R}^+} \left( \frac{-\Delta U_k}{U_k} \right)^{\frac{N+1}{2}} \zeta_N \, \mathrm{d}\zeta = \int_{B_{2R}^+} -\Delta U_k \frac{(-\Delta U_k)^{\frac{N-1}{2}}}{U_k^{\frac{N+1}{2}}} \zeta_N \, \mathrm{d}\zeta \le \int_{B_{2R}^+} -\Delta U_k \zeta_N \, \mathrm{d}\zeta \le \int_{B_2^+} g_k \zeta_N \,\mathrm{d}\zeta.
\]
Combining this estimate with \eqref{eq:new g_k limit} and \eqref{eq:38}, we absorb the corresponding term into the left-hand side for all sufficiently large $k$. Since $\varphi=1$ on $B_R$, this yields
\[
\int_{B_R^+} (U_k^\lambda)^{\frac{N+1}{N-1}} \zeta_N \, \mathrm{d}\zeta \leq C \left( \int_{B_{2R}^+} U_k^\lambda \zeta_N \,\mathrm{d}\zeta\right)^{\frac{N+1}{N-1}}.
\]
where $C$ depends on $N$, $\lambda$, and $R$, but not on $k$.

Set $\lambda _{j}=\frac{3N-5}{3N-6}\left [ \frac{N+1}{N-1}  \right ]^{j}$, $j\ge0$. To establish the initial bound for the iteration, we first prove the following estimate for the Green potential.
\begin{lem}\label{lem 3.3}
 Let $N \ge 3$ and  $\lambda_0 = \frac{3N-5}{3N-6}$. Define 
 $$\mathcal{I}[g_k](\zeta) = \int_{B_2^+} G(\zeta, \xi) g_k(\xi) \,\mathrm{d} \xi.$$ Then, 
\begin{equation} \label{eq:main_goal}
    \| \mathcal{I}[g_k] \|_{L^{\lambda_0}(B_1^+, \zeta_N\,\mathrm{d} \zeta)} \le C \| g_k \|_{L^1(B_2^+, \xi_N\,\mathrm{d} \xi)},
\end{equation}
where $C$ depends only on $N$.
\end{lem}
\begin{proof} By Minkowski's integral inequality, 
\begin{align*}
    \left( \int_{B_1^+} \left| \int_{B_2^+} G(\zeta, \xi) g_k(\xi)\, \mathrm{d} \xi \right|^{\lambda_0} \zeta_N\, \mathrm{d} \zeta \right)^{\frac{1}{\lambda_0}} 
    &\le \int_{B_2^+} |g_k(\xi)| \left( \int_{B_1^+} |G(\zeta, \xi)|^{\lambda_0} \zeta_N\, \mathrm{d} \zeta \right)^{\frac{1}{\lambda_0}}\, \mathrm{d} \xi.
\end{align*}
For $\xi\in B_2^+$, set
\begin{equation} \label{eq:J_def}
    \mathcal{J}(\xi) := \int_{B_1^+} |G(\zeta, \xi)|^{\lambda_0} \zeta_N\, \mathrm{d} \zeta.
\end{equation}
Writing $r = |\zeta - \xi|$. We decompose $B_1^+$ as
$$
D_1 = \left\{ \zeta \in B_1^+ : r \le \frac{\xi_N}{2} \right\},\qquad  D_2 = B_1^+ \setminus D_1.
$$
and write $\mathcal J=\mathcal J_1+\mathcal J_2$,
where $\mathcal J_i$ denotes the integral over $D_i$.

On $D_1 $, we have $\frac{1}{2}\xi_N \le \zeta_N \le \frac{3}{2}\xi_N$. By  Proposition~\ref{prop1},
\[
\mathcal{J}_1 \le C \int_{D_1} \left( \frac{1}{r^{N-2}} \right)^{\lambda_0} \xi_N\, \mathrm{d} \zeta \le C \xi_N \int_0^{\frac{\xi_N}{2}} r^{-(N-2)\lambda_0} r^{N-1} \,\mathrm{d} r= C \xi_N^{\frac{8}{3}}.
\]
Since $\frac83>\lambda_0$, we conclude that $\mathcal{J}_1(\xi)\le C\xi_N^{\lambda_0}$.

On $D_2$, Proposition~\ref{prop1} and $\zeta_N<1$ yield
\[
\mathcal{J}_2 \le C \int_{D_2} \left( \frac{\xi_N}{r^{N-1}} \right)^{\lambda_0} \zeta_N\, \mathrm{d} \zeta \le C \xi_N^{\lambda_0} \int_{D_2} r^{-(N-1)\lambda_0} \,\mathrm{d} \zeta \le C \xi_N^{\lambda_0}.
\]
since $(N-1)\lambda_0<N$.

Combining the two estimates, we obtain $$\mathcal{J}(\xi) = \mathcal{J}_1 + \mathcal{J}_2 \le C \xi_N^{\lambda_0}.$$
Substituting this bound into Minkowski's inequality yields
\begin{align*}
    \| \mathcal{I}[g_k] \|_{L^{\lambda_0}} 
    &\le \int_{B_2^+} |g_k(\xi)| \left( C \xi_N^{\lambda_0} \right)^{\frac{1}{\lambda_0}}\, \mathrm{d} \xi \\
    &= C \int_{B_2^+} |g_k(\xi)| \xi_N\, \mathrm{d} \xi \\
    &= C \| g_k \|_{L^1(B_2^+, \xi_N\, \mathrm{d} \xi)}.
\end{align*}
This proves \eqref{eq:main_goal}.
\end{proof}

By lemma~\ref{lem 3.3} and \eqref{eq:new g_k limit}, 
\[
\lim_{k\to\infty}
\|U_k-m\zeta_N\|_{L^{\lambda_0}(B_1^+, \zeta_N\,\mathrm{d}\zeta)}
=0.
\]
Consequently,
\begin{equation}\label{eq:first literation}
\lim_{k\to\infty}
\int_{B_1^+}U_k^{\lambda_0}\zeta_N\,\mathrm{d}\zeta
=
m^{\lambda_0}\int_{B_1^+}\zeta_N^{\lambda_0+1}\,\mathrm{d}\zeta
<\infty.
\end{equation}

Let $l:=\min\left\{j\ge0:\lambda_j>N+1\right\}$. Then $\lambda_{l-1}\leq N+1<\lambda_l$. By the finite iteration above, we obtain
 $$  \limsup_{k \to \infty }  \int_{B_{\frac{1}{2^{l+1} } }^{+} }U_{k}^{\lambda _{l+1} } \zeta _{N}\, \mathrm{d}\zeta < \infty ,$$
and
\begin{equation}\label{eq:g_k contradiction}
\limsup _{k \to \infty } \int_{B_{\frac{1}{2^{l+1} } }^{+} }g_{k}^{\lambda _{l} } \zeta _{N}\, \mathrm{d}\zeta < \infty. 
\end{equation}

To obtain a contradiction, we use the following
kernel estimate.

\begin{prop}\label{prop: inte finite}
Let $N\ge3$ and $R>0$. For every exponent $m$ satisfying 
    \begin{equation}
        0<m < \frac{N+1}{N}.
    \end{equation}
    Then
    \[
        \limsup_{k\to\infty} I_k=\limsup_{k\to\infty}\int_{B_{R}^{+}} \frac{\xi_N}{\left( |\vec{a}_k - \xi|^{N-2} |\vec{a}_k - \bar{\xi}|^2 \right)^{m} } \, \mathrm{d}\xi  < \infty.
    \]
\end{prop}
\begin{proof}
Set $ \alpha_k:=|a_k|=a_{k,N}$. Since $\alpha_k\to0$, we have $2\alpha_k<R$ for all sufficiently large $k$.
Decompose
\[B_R^+ =D_k^{(1)}\cup D_k^{(2)},\]
where
\[D_k^{(1)}=\left\{\xi\in B_R^+:\ |\xi|<2\alpha_k\right\},
\qquad D_k^{(2)}=\left\{\xi\in B_R^+:\ |\xi|\ge2\alpha_k\right\}.
\]
and write
\[
I_k=I_k^{(1)}+I_k^{(2)}.
\]

We first estimate $I_k^{(1)}$. With the change of variables $\xi=\alpha_k\eta$, we obtain 
    \begin{align*}
        I_k^{(1)} 
        &=\alpha_k^{N+1-Nm}\int_{B_2^+}\frac{\eta_N}{|e_N-\eta|^{(N-2)m}|e_N-\bar{\eta}|^{2m}}\,\mathrm{d}\eta .\\
       &\le C\alpha_k^{N+1-Nm}\int_{B_2^+}\frac{1}{|e_N-\eta|^{(N-2)m}}\,\mathrm{d}\eta .\\
        &\le C \alpha_k^{N+1-Nm},
    \end{align*}
Here we used $\eta_N\leq2$, $|e_N-\bar\eta|\geq1$, and
$(N-2)m<N$. Since $N+1-Nm>0$, it follows that
\begin{equation}\label{eq:near-field-limit}
\lim_{k\to\infty}I_k^{(1)}=0
\end{equation}

Next, for $\xi\in D_k^{(2)}$,
\[
|\vec{a}_k - \xi| \ge |\xi| - \alpha_k  \ge \frac{1}{2}|\xi|,\qquad |\vec{a}_k - \bar{\xi}|  \ge |\xi| .
\]
Therefore, 
\[\frac{\xi_N}{\left( |\vec{a}_k - \xi|^{N-2} |\vec{a}_k - \bar{\xi}|^2 \right)^{m}} \le \frac{|\xi|}{\left( ( \frac{1}{2}|\xi| )^{N-2} ( |\xi| )^2 \right)^{m}} = 2^{(N-2)m} |\xi|^{1-Nm}
\]
The last function is integrable on $B_R^+$,  since
\[
\int_0^Rr^{N-Nm}\,\mathrm{d}r<\infty
\]       
Consequently,
\begin{equation}\label{eq:far-field-bound}
\limsup_{k\to\infty}I_k^{(2)}<\infty.
\end{equation}
Combining  \eqref{eq:near-field-limit} and \eqref{eq:far-field-bound}, we conclude that
    \begin{equation}\label{eq:I_k}
        \limsup_{k\to\infty} I_k  < \infty.
    \end{equation}  
\end{proof}

Using  \eqref{eq:g_k contradiction} and Proposition~\ref{prop: inte finite}, along with H\"older's inequality, we obtain 
\begin{equation}\label{eq:g_k contradiction2}
\limsup_{k\to\infty} \int_{B_{\frac{1}{2^{l+1} } }^{+}} \frac{g_k(\xi)\xi_N}{|\vec{a}_k - \xi|^{N-2} |\vec{a}_k - \bar{\xi}|^2} \, \mathrm{d}\xi < \infty.
\end{equation}
Meanwhile, by \eqref{eq:new g_k limit},
\begin{equation}\label{eq:g_k contradiction3}
\lim_{k\to\infty} \int_{B_2^+\setminus B_{\frac{1}{2^{l+1} } }^{+}} \frac{g_k(\xi)\xi_N}{|\vec{a}_k - \xi|^{N-2} |\vec{a}_k - \bar{\xi}|^2} \, \mathrm{d}\xi =0.
\end{equation}
Combining \eqref{eq:g_k contradiction2} and \eqref{eq:g_k contradiction3}, we obtain
\begin{equation}
\limsup_{k\to\infty} \int_{B_{{2} }^{+}} \frac{g_k(\xi)\xi_N}{|\vec{a}_k - \xi|^{N-2} |\vec{a}_k - \bar{\xi}|^2} \, \mathrm{d}\xi < \infty,
\end{equation}
which contradicts the blow-up relation \eqref{eq:new local blow up}. This rules out Case~2 and completes
the proof of \eqref{eq:uniform}.
\end{proof}

\section{Green-Potential Asymptotics and Removability Criteria}

\begin{lem} \label{lemma:4.1}
Assume that $u$ satisfies the hypotheses of Theorem~\ref{thm 1.2} with homogeneous Dirichlet boundary  data. Let 
\begin{equation}
L(x) = \int_{\mathbb{R}_+^N} G(x,y)\, \mathrm{d}\mu(y),
\end{equation}
Then
\[
\lim_{\substack{x\to0\\x\in\mathbb R^N_+}}
\frac{|x|^N}{x_N}L(x)=0.
\]
\end{lem}
\begin{proof}
For sufficiently small $|x|$, write $L(x)=L_1+L_2+L_3$,
where
\[
L_i=\int_{\Omega_i}G(x,y)\,\mathrm{d}\mu(y),
\qquad i=1,2,3,
\]
and
\[
\begin{aligned}
\Omega_1
&=\left\{y\in\mathbb R^N_+:|x-y|\leq\frac{|x|}{2}\right\},\\
\Omega_2
&=\left\{y\in\mathbb R^N_+:
\frac{|x|}{2}<|x-y|<\sqrt{|x|}\right\},\\
\Omega_3
&=\left\{y\in\mathbb R^N_+:|x-y|\geq\sqrt{|x|}\right\}.
\end{aligned}
\]
\paragraph{Estimate for $L_3$:}
 For $y \in \Omega_3$, Consider two cases:
\begin{itemize}
    \item If $|y| \ge 1$, then for small $|x|$, we have  
    \[
    \left| \frac{x}{\sqrt{|x|}} - \frac{y}{\sqrt{|x|}} \right| \geq \frac{|y|}{2\sqrt{|x|}} \geq \frac{|y|}{2} \geq \frac{1+|y|}{4}.
    \]
    \item If $|y| \le 1$, then, by the definition of $\Omega_3$
    \[
    \left| \frac{x}{\sqrt{|x|}} - \frac{y}{\sqrt{|x|}} \right|^N \ge ( \frac{\left|x-y\right|}{\sqrt{|x|}}  )^N  \ge 1,
    \]
     By choosing $C \le 2^{-N}$, we have
    \[
    \left| \frac{x}{\sqrt{|x|}} - \frac{y}{\sqrt{|x|}} \right|^N \geq C(1+|y|)^N.
    \]
\end{itemize}

Thus, for $y \in \Omega_3$,
\begin{equation}\label{eq:inequality1}
 |x-y|^N \geq C |x|^{\frac{N}{2}} (1+|y|)^N.
\end{equation}
By the estimate \eqref{eq:inequality1} and  Proposition~\ref{prop1}, we obtain
\begin{equation}\label{eq:L3 result}
L_3 \leq C \int_{\Omega_3} \frac{x_N y_N}{|x-y|^N} \, \mathrm{d}\mu(y) \leq C \frac{x_N}{|x|^{\frac{N}{2}}} \int_{\Omega_3} \frac{y_N}{(1+|y|)^N} \, \mathrm{d}\mu(y) = o\!\left(\frac{x_N}{|x|^N}\right) \qquad \text{as } |x| \to 0^+.
\end{equation}

\paragraph{Estimate for $L_2$:}
In this region, $|x-y| \ge |x|/2$. Hence,  
\begin{equation}
\begin{aligned}
L_2& \leq C \int_{\Omega_2} \frac{x_N y_N}{|x-y|^N} \, \mathrm{d}\mu(y)\\
&\leq C 2^N \frac{x_N}{|x|^N} \int_{\frac{|x|}{2} \leq |x-y| < \sqrt{|x|}} y_N \, \mathrm{d}\mu(y)\\
& = o\!\left(\frac{x_N}{|x|^N}\right) \qquad \text{as } |x| \to 0^+.
\end{aligned}
 \end{equation}

\paragraph{Estimate for $L_1$:}
By Theorem~\ref{thm:main_bound}, there exist $C>0$ and $\delta >0$ such that
\[
u(y) \le C \frac{y_N}{|y|^N} \leq \frac{C}{|y|^{N-1}},\qquad 0 <|y|<\delta .
\]
Consequently,
\[
0\le -\Delta u(y) \leq  u(y)^{\frac{N+1}{N-1}} \le \frac{C}{|y|^{N+1}}.
\]
For $y\in\Omega_1$, we have $\frac{|x|}{2} \le |y|\le\frac{3|x|}{2}$, and hence, for sufficiently
small $|x|$,
\[
0\le -\Delta u(y) \leq \frac{C}{|x|^{N+1}}.
\]

To estimate $L_1$, set
\[
r(x)=|x|
\left(
\frac{N+1}{C\omega_N}
\int_{\Omega_1}(-\Delta u(y))y_N\,\mathrm{d}y
\right)^{\frac1{N+1}}.
\]
By \eqref{eq:potential_cond},
\[
\lim_{\substack{x\to0\\x\in\mathbb R^N_+}}
\frac{r(x)}{|x|}=0.
\]
If $r(x)=0$, then $L_1=0$. Otherwise, for sufficiently
small $|x|$, write $L_1=L_{1,1}+L_{1,2}$, where
\[
L_{1,1}
=\int_{\substack{y\in\mathbb R^N_+\\|x-y|\leq r(x)}}
G(x,y)\,\mathrm{d}\mu(y),
\qquad
L_{1,2}
=\int_{\substack{y\in\mathbb R^N_+\\
r(x)<|x-y|\leq|x|/2}}
G(x,y)\,\mathrm{d}\mu(y).
\]

For $L_{1,2}$,
\begin{equation}\label{eq:L 12}
\begin{aligned}
L_{1,2}&\le C\int_{r(x) \leq |x-y| \leq \frac{|x|}{2}} \frac{x_N y_N}{|x-y|^N} \, \mathrm{d}\mu(y) \\
&\le C\frac{x_N}{r(x)^N} \int_{r(x) \leq |x-y| \leq \frac{|x|}{2}} -\Delta u(y) y_N \, \mathrm{d}y \\
&\le \frac{C \omega_N}{N+1} \frac{x_N r(x)}{|x|^{N+1}} = o\!\left( \frac{x_N}{|x|^N} \right) \qquad \text{as } |x| \to 0^+.
\end{aligned}
\end{equation}

For $L_{1,1}$:
\begin{equation}\label{eq:L 11}
\begin{aligned}
L_{1,1} 
&\le C \frac{x_N}{|x|^{N+1}} \left( \int_{\substack{|x-y| \leq r(x)\\y\in \mathbb{R}_+^N}} \frac{1}{|x-y|^{N-1}} \, \mathrm{d}y \right) \\
&\le C\frac{x_N}{|x|^{N+1}}\int_{|z| \leq r(x)}\frac{1}{|z|^{N-1}} \, \mathrm{d}z \\
& \le C\frac{x_Nr(x)}{|x|^{N+1}}=o\!\left( \frac{x_N}{|x|^N} \right) \qquad \text{as } |x| \to 0^+.
\end{aligned}
\end{equation}
Combining the estimates for $L_1, L_2, $ and $L_3$, we conclude that
\[
\lim_{\substack{x\to0\\x\in\mathbb R^N_+}}
\frac{|x|^N}{x_N}L(x)=0.
\]
\end{proof}

By the representation formula and Lemma~\ref{lemma:4.1}, if $\nu(\{0\})>0$, then
\begin{equation}\label{eq:u rep}
    u(x) = \frac{2}{N\omega_N}\nu(\{0\}) \frac{x_N}{|x|^N} + o\!\left(\frac{x_N}{|x|^N}\right) \qquad\text{as }x\to0,\quad x\in\mathbb R_+^N.
\end{equation}
This proves alternative~(ii) of Theorem~\ref{thm 1.2} in the homogeneous case.

To treat the bounded case, we first establish a local
removability result. For any $\rho>0$, set
\[
B_\rho^+
=
\{x\in\mathbb R^N:|x|<\rho,\ x_N>0\},
\qquad
\Gamma_\rho
=
\{(x',0)\in\mathbb R^N:|x'|<\rho\}.
\]

\begin{lem}\label{lem:local-removability}
Let $N\ge3$, and let $\tau\in C^2(B_\rho^+)\cap C\bigl(\overline{B_\rho^+}\setminus\{0\}\bigr)$ be nonnegative. Suppose that, for some $C_2\ge0$,
\begin{equation}\label{eq:bounded-laplacian}
\begin{cases}
0\le-\Delta\tau\le C_2 & \text{in }B_\rho^+,\\
\tau=0 & \text{on }\Gamma_\rho\setminus\{0\},
\end{cases}
\end{equation}
and
\begin{equation}\label{eq:sub-poisson-growth}
\lim_{\substack{x\to0\\x\in B_\rho^+}}
\frac{|x|^N}{x_N}\tau(x)=0.
\end{equation}
Then $\tau$ extends to a function in
$C^{1,\alpha}(\overline{B_{\rho/2}^+})$
for every $0<\alpha<1$, with $\tau(0)=0$.
Moreover, there exists  $C>0$, depending on
$N$, $\rho$, $C_2$, and $\tau$, such that
\[
0\le\tau(x)\le Cx_N,
\qquad x\in B_{\rho/2}^+.
\]
\end{lem}

\begin{proof}
Set $f_2=-\Delta\tau\in L^\infty(B_\rho^+)$, and let
$g\in W_0^{1,2}(B_\rho^+)$ be the unique weak solution of
\[
\begin{cases}
-\Delta g=f_2 & \text{in }B_\rho^+,\\
g=0 & \text{on }\partial B_\rho^+.
\end{cases}
\]
Define
\[
\Psi(x)=Ax_N(\rho-x_N),
\qquad A=1+\frac{C_2}{2}.
\]
Since $0\le f_2\le C_2$, $\Psi\ge0$ on
$\partial B_\rho^+$, and $-\Delta\Psi=2A\geq f_2$,
the weak comparison principle gives
\begin{equation}\label{eq:g-linear-bound}
0\leq g(x)\leq\Psi(x)\leq A\rho x_N
\qquad\text{in }B_\rho^+.
\end{equation}
Local interior and flat-boundary $W^{2,p}$ estimates,
followed by Sobolev embedding (\cite{GilbargTrudinger2001}), yield
\[
g\in C^{1,\alpha}(\overline{B_{\rho/2}^+})
\qquad\text{for every }0<\alpha<1.
\]

Set $h = \tau - g$. Then
\[
\begin{cases}
-\Delta h = 0 & \text{in } B_\rho^+, \\
h = 0 & \text{on } \Gamma_{\rho}\setminus\{0\}. 
\end{cases}
\]
The equation holds distributionally, so Weyl's lemma gives $h \in C^\infty(B_\rho^+)$. Define its odd extension to $B_\rho\setminus\{0\}$ by
\[
H(x',x_N)
=
\begin{cases}
h(x',x_N), & x_N>0,\\[1mm]
0, & x_N=0,\ x'\neq 0,\\[1mm]
-h(x',-x_N), & x_N<0.
\end{cases}
\]
Since $h$ vanishes continuously on
$\Gamma_\rho\setminus\{0\}$, the reflection principle\cite[Theorem~4.12]{Axler2001} yields
\[
-\Delta H=0
\qquad\text{in } B_\rho\setminus\{0\}.
\]
By \eqref{eq:sub-poisson-growth} and \eqref{eq:g-linear-bound}, 
\[
\frac{|x|^N}{x_N}|h(x)|
\le
\frac{|x|^N}{x_N}\tau(x)+A\rho|x|^N
\]
and therefore
\[
\lim_{\substack{x\to0\\x\in B_\rho^+}}
\frac{|x|^N}{x_N}|h(x)|=0.
\]
Since $x_N\leq|x|$, odd reflection gives
\[
\lim_{\substack{x\to0\\x\in B_\rho\setminus\{0\}}}
|x|^{N-1}|H(x)|=0.
\]

We now show that the origin is a removable singularity of $H$. By the harmonic Laurent expansion (\cite[Theorem~10.1]{Axler2001}),
\[
H(x)
=
\sum_{m=0}^{\infty} P_m(x)
+
\sum_{m=0}^{\infty}
\frac{Q_m(x)}{|x|^{2m+N-2}},
\]
where $P_m$ and $Q_m$ are homogeneous harmonic polynomials of degree
$m$.

The condition $H(x)=o\bigl(|x|^{1-N}\bigr)$ implies that $Q_m=0$ for every $m\ge 1$. Indeed, fix $m\ge1$ and using the orthogonality of spherical harmonics, we obtain
\[
\begin{aligned}
\int_{S^{N-1}} H(r\theta)Q_m(\theta)\,\mathrm{d}\sigma(\theta)
&=
r^m\int_{S^{N-1}}
P_m(\theta)Q_m(\theta)\,\mathrm{d}\sigma(\theta)
\\
&\quad+
r^{-(m+N-2)}
\int_{S^{N-1}}Q_m(\theta)^2\,\mathrm{d}\sigma(\theta).
\end{aligned}
\]
Multiplying by $r^{m+N-2}$ gives
\[
\begin{aligned}
&r^{2m+N-2}
\int_{S^{N-1}}P_m(\theta)Q_m(\theta)\,d\sigma(\theta)
+
\int_{S^{N-1}}Q_m(\theta)^2\,d\sigma(\theta)
\\
&\hspace{4cm}=o(r^{m-1})
\qquad\text{as }r\to0.
\end{aligned}
\]
Letting $r\to0$, we find
\[
\int_{S^{N-1}}Q_m(\theta)^2\,d\sigma(\theta)=0.
\]
and hence $ Q_m=0 $ for every $m\ge1$.

The only remaining possible singular term is
$Q_0|x|^{2-N}$, where $Q_0$ is constant. Since $H$ is odd in $x_N$, uniqueness of the Laurent expansion forces this term to be odd as well. It is even in $x_N$, so $Q_0=0$.

Thus, $H$ extends harmonically to $B_\rho$. The extension, still denoted by $H$, remains odd in $x_N$,
and therefore
\[
H(x',0)=0
\qquad\text{for }|x'|<\rho.
\]
Interior estimates give
\[
\sup_{B_{\rho/2}}|\partial_{x_N}H(x)|\le C.
\]
Consequently, for $x\in B_{\rho/2}^+$, 
\[
|h(x)|
=
|H(x',x_N)-H(x',0)|
=
\left|
\int_0^{x_N}\partial_{x_N}H(x',t)\,\mathrm{d}t
\right|
\le Cx_N.
\]
Together with \eqref{eq:g-linear-bound}, this yields
\[
0\le \tau(x)\le Cx_N,
\qquad x\in B_{\rho/2}^+.
\]
Finally, $\tau=g+H$ in $B_{\rho/2}^+$, so $\tau\in C^{1,\alpha}(\overline{B_{\rho/2}^+})$
for every $0<\alpha<1$, with $\tau(0)=0$.
\end{proof}

\begin{rmk}\label{rmk:local-removability}
Lemma \ref{lem:local-removability} remains valid if 
$\tau\in C^2(B_\rho^+)$ is replaced by
$\tau\in W_{\mathrm{loc}}^{2,q}(B_\rho^+)$ for some $1<q<\infty$, with the differential inequalities
interpreted almost everywhere. All other assumptions
remain unchanged.
\end{rmk}

We return to the case $\nu(\{0\})=0$.
Suppose that $u$ is bounded near the origin, and choose $\rho>0$ such that $u\in L^\infty(B_\rho^+)$. Then
\[
0\le-\Delta u
\le u^{\frac{N+1}{N-1}}
\le \|u\|_{L^\infty(B_\rho^+)}^{\frac{N+1}{N-1}}.
\]
Moreover, the representation formula and Lemma~\ref{lemma:4.1} imply
\[
\lim_{\substack{x\to0\\x\in B_\rho^+}}
\frac{|x|^N}{x_N}u(x)=0.
\]

Applying the lemma~\ref{lem:local-removability} with $\tau=u$, we conclude that
$u$ extends to a function in$C^{1,\alpha}(\overline{B_{\rho/2}^+})$
for every $0<\alpha<1$, with $u(0)=0$.
This completes the proof of Theorem~\ref{thm 1.2}, alternative~(i), for the homogeneous subcase where the solution is bounded near the origin.

It remains to consider $\nu(\{0\})=0$ with $u$ unbounded
in every neighborhood of the origin.

\section{Logarithmic Lower Bounds}
Throughout this section, we assume that $\nu(\{0\})=0$
and that the origin is a nonremovable boundary singularity.

We first record the boundary regularity needed below. Fix $x_0\in\partial\mathbb R^N_+\setminus{0}$ and choose $r>0$ such that $2r<|x_0|$. By continuity, $u$ is bounded on $\overline{B_{2r}(x_0)\cap\mathbb R^N_+}$. Inequality $0\le-\Delta u\le u^{(N+1)/(N-1)}$ therefore implies that $-\Delta u\in L^\infty(B_{2r}(x_0)\cap\mathbb R^N_+)$. Since $u=0$ on the flat boundary, local boundary $W^{2,p}$ estimates and Sobolev embedding yield
\[
u\in C^{1,\alpha}\bigl(\overline{B_r(x_0)\cap\mathbb R^N_+}\bigr)
\qquad\text{for every }0<\alpha<1.
\]

Let $r=|x|$, $t=\log(1/r)$, and $\sigma=x/|x|\in S^{N-1}_+$. Define 
\[
v(t,\sigma)=r^{N-1}u(r\sigma).
\]
A direct computation gives
\begin{equation}
0\le-\bigl(v_{tt}+Nv_t+(N-1)v+\Delta'v\bigr)\le v^{\frac{N+1}{N-1}},
\label{eq:EF-inequality}
\end{equation}
where $\Delta'$ denotes the Laplace–Beltrami operator on $S^{N-1}$.

Let $\phi_1(\sigma)=\sigma_N$, so that
\[
-\Delta'\phi_1=(N-1)\phi_1 \quad\text{in }S^{N-1}_+,
\qquad
\phi_1=0 \quad\text{on }\partial S^{N-1}_+.
\]
Set
\[
z(t)=\int_{S^{N-1}_+}
v(t,\sigma)\phi_1(\sigma)\,\mathrm{d}\sigma.
\]
Multiplying \eqref{eq:EF-inequality} by $\phi_1$ and
integrating over $S^{N-1}_+$, using $v=\phi_1=0$ on the boundary, we obtain
\begin{equation}
0\le -(z_{tt}+Nz_t)
\le
\int_{S^{N-1}_+}
v^{\frac{N+1}{N-1}}\phi_1\,\mathrm{d}\sigma.
\label{eq:projection-inequality}
\end{equation}

To analyze \eqref{eq:projection-inequality}, we first
establish a uniform Harnack estimate for $\frac{u}{x_N}$ on small half-annuli.
Fix $\delta>0$ sufficiently small. For
$\varepsilon\in(0,\frac{1}{2})$ and $0<r<\varepsilon\delta$, set
\begin{equation}
\Omega_r^\varepsilon
=\left\{x\in\mathbb R^N_+:\varepsilon r\le |x|\le \frac{r}{\varepsilon}\right\}.
\label{eq:half-annulus}
\end{equation}
Define
\[
w(x)=\frac{u(x)}{x_N},
\qquad x_N>0.
\]
Then 
\begin{equation}
0\le
-\Delta w-\frac{2}{x_N}\partial_{x_N}w
\le x_N^{\frac{2}{N-1}}w^{\frac{N+1}{N-1}}.
\label{eq:w-inequality}
\end{equation}

The boundary regularity established above implies
that $w$ extends continuously to the flat boundary
away from the origin, with
\[
w(x',0)=\partial_{x_N}u(x',0)>0,\qquad x'\ne0.
\]
where positivity follows from the Hopf boundary point lemma. Thus, $w$ is bounded and strictly positive
on every compact half-annulus away from the origin.

We remove the singular first-order term in
\eqref{eq:w-inequality} by lifting the problem
to $\mathbb R^{N+2}$.
Write
\[
\widetilde x=(x',\eta)\in\mathbb R^{N-1}\times\mathbb R^3,\qquad s=|\eta|,
\]
and define
\[
\widetilde w(x',\eta)=w(x',s)=\frac{u(x',s)}{s},\qquad s>0.
\]
On
\[
\Sigma=\{(x',\eta)\in\mathbb R^{N+2}:\eta=0\},
\]
extend $\tilde w$ continuously away from the origin by
$\tilde w(x',0)=\partial_{x_N}u(x',0)$.

For $s>0$, direct differentiation yields
\[
\Delta_{N+2}\widetilde w=\Delta_{x'}w+w_{ss}+\frac{2}{s}w_s=\frac{\Delta_Nu(x',s)}{s}.
\]
Set
\[
F(x',\eta)=-\frac{\Delta_Nu(x',s)}{s},\quad s>0,\qquad F=0\quad\text{on }\Sigma.
\]
Then, outside $\Sigma$,
\[
0\le -\Delta_{N+2}\widetilde w=F \le s^{\frac{2}{N-1}}\widetilde w^{\frac{N+1}{N-1}},\qquad\text{outside }\Sigma.
\]
In particular, $\widetilde w$ and $F$ are locally
bounded in $B_\delta^{N+2}(0)\setminus\{0\}$.

We next show that the equation extends across $\Sigma$
in the distributional sense.
Fix $0<\rho_1<\rho_2<\delta$ and set
\[
A_{\rho_1,\rho_2}
=
\left\{
\widetilde x\in\mathbb R^{N+2}:
\rho_1<|\widetilde x|<\rho_2
\right\}.
\]
Choose $\chi\in C^\infty([0,\infty))$ such that
\[
0\le\chi\le1,\qquad
\chi=0\ \text{on }[0,1],\qquad
\chi=1\ \text{on }[2,\infty).
\]
and define
\[
\chi_\tau(x',\eta)=\chi\left(\frac{|\eta|}{\tau}\right),
\qquad \tau>0.
\]
Then
\[
|\nabla\chi_\tau|\le C\tau^{-1},
\qquad
|\Delta\chi_\tau|\le C\tau^{-2},
\]
with both derivatives supported in
$\{\tau<|\eta|<2\tau\}$.

Since $\psi\chi_\tau$ is supported away from $\Sigma$ for  any $\psi\in C_0^\infty(A_{\rho_1,\rho_2})$, it follows that 
\[
\int_{A_{\rho_1,\rho_2}}
\widetilde w\bigl(-\Delta(\psi\chi_\tau)\bigr)
\,\mathrm{d}\widetilde x
=
\int_{A_{\rho_1,\rho_2}}
F\psi\chi_\tau\,\mathrm{d}\widetilde x.
\]
Expanding the Laplacian gives
\begin{align*}
\int_{A_{\rho_1,\rho_2}}
\widetilde w\chi_\tau(-\Delta\psi)\,d\widetilde x
={}&
\int_{A_{\rho_1,\rho_2}}
F\psi\chi_\tau\,\mathrm{d}\widetilde x
\\
&+
2\int_{A_{\rho_1,\rho_2}}
\widetilde w\,\nabla\psi\cdot\nabla\chi_\tau
\,\mathrm{d}\widetilde x
+\int_{A_{\rho_1,\rho_2}}
\widetilde w\psi\,\Delta\chi_\tau
\,\mathrm{d}\widetilde x.
\end{align*}
Because $\eta\in\mathbb R^3$ and $\psi$ have compact
support,
\[
\left|
\operatorname{supp}\psi
\cap\{\tau<|\eta|<2\tau\}
\right|
\le C_\psi\tau^3.
\]
Consequently,
\[
\left|
2\int_{A_{\rho_1,\rho_2}}
\tilde w\nabla\psi\cdot\nabla\chi_\tau\,d\tilde x
\right|
+
\left|
\int_{A_{\rho_1,\rho_2}}
\tilde w\psi\Delta\chi_\tau\,d\tilde x
\right| \leq
C_\psi\|\tilde w\|_{L^\infty(A_{\rho_1,\rho_2})}
(\tau^2+\tau).
\]
Letting $\tau\to 0$ and applying dominated convergence,
we obtain
\[
\int_{A_{\rho_1,\rho_2}}
\widetilde w(-\Delta\psi)\,\mathrm{d}\widetilde x
=
\int_{A_{\rho_1,\rho_2}}F\psi\,\mathrm{d}\widetilde x.
\]
Since $\rho_1$ and $\rho_2$ are arbitrary, $-\Delta_{N+2}\widetilde w=F$ holds in the sense of distributions in
$B_\delta^{N+2}(0)\setminus\{0\}$. Thus,
\begin{equation}
0\le-\Delta_{N+2}\widetilde w
\le|\eta|^{\frac{2}{N-1}}\widetilde w^{\frac{N+1}{N-1}}
\quad\text{in }
\mathcal D'\bigl(B_\delta^{N+2}(0)\setminus\{0\}\bigr).
\label{eq:lifted-inequality}
\end{equation}
Local elliptic regularity yields
\[
\widetilde w
\in
W_{\mathrm{loc}}^{2,q}
\bigl(B_\delta^{N+2}(0)\setminus\{0\}\bigr)
\qquad\text{for every }1<q<\infty.
\]
Its continuous representative agrees with the extension
defined above.

We now establish a uniform Harnack estimate directly
from \eqref{eq:lifted-inequality}.
\begin{lem}\label{lem:harnack}
Fix $\varepsilon\in(0,1/2)$.
There exists a constant $C=C(N,\varepsilon)>0$ such that
\[
\sup_{x\in\Omega_r^\varepsilon}w(x)
\le
C\inf_{x\in\Omega_r^\varepsilon}w(x)
\]
for all sufficiently small $r>0$.
The threshold for $r$ may depend on $u$.
\end{lem}
\begin{proof}
Consider the fixed lifted annuli
\[
D_\varepsilon
=
\left\{
\xi\in\mathbb R^{N+2}:
\frac{\varepsilon}{2}<|\xi|<\frac{2}{\varepsilon}
\right\},
\qquad
K_\varepsilon
=
\left\{
\xi\in\mathbb R^{N+2}:
\varepsilon\le|\xi|\le\frac{1}{\varepsilon}
\right\}.
\]
Then $K_\varepsilon\Subset D_\varepsilon$.

For $0<r<\varepsilon\delta/2$, define
\[
\widetilde w_r(\xi)=\widetilde w(r\xi),
\qquad \xi\in D_\varepsilon.
\]
Writing $\widetilde x=r\xi=(x',\eta)$, we obtain from 
\eqref{eq:lifted-inequality} 
\[
0\le
\frac{-\Delta_\xi\widetilde w_r(\xi)}
     {\widetilde w_r(\xi)}
=
r^2
\frac{-\Delta_{N+2}\widetilde w(\widetilde x)}
     {\widetilde w(\widetilde x)}
\le
r^2|\eta|^{\frac{2}{N-1}}
\widetilde w(\widetilde x)^{\frac{2}{N-1}}
\]
for almost every $\xi\in D_\varepsilon$.

In the present zero-mass case, $$\lim_{\substack{x\to0\\x\in\mathbb R^N_+}}\frac{|x|^N}{x_N}u(x)=0.$$
By the definition and continuity of the lifting,  
\[
\lim_{\substack{\widetilde x\to0\\\widetilde x\ne0}}
|\widetilde x|^N\widetilde w(\widetilde x)=0.
\]
Since $|\eta|\le|\widetilde x|$ and
$r=\frac{|\widetilde x|}{|\xi|}$, we have
\[
r^2|\eta|^{\frac{2}{N-1}}
\widetilde w(\widetilde x)^{\frac{2}{N-1}}
\le
\frac{1}{|\xi|^2}
\left(
|\widetilde x|^N\widetilde w(\widetilde x)
\right)^{\frac{2}{N-1}}.
\]
Therefore,
\[
\operatorname*{ess\,sup}_{\xi\in D_\varepsilon}
\frac{-\Delta_\xi\widetilde w_r(\xi)}
     {\widetilde w_r(\xi)}
\le
\frac{4}{\varepsilon^2}
\sup_{\widetilde x\in rD_\varepsilon}
\left(
|\widetilde x|^N\widetilde w(\widetilde x)
\right)^{\frac{2}{N-1}}.
\]
and the right-hand side has limit zero as $r\to 0$. Thus, for all sufficiently small $r>0$,
\[
0\le-\Delta_\xi\widetilde w_r
\le\widetilde w_r
\quad\text{weakly in }D_\varepsilon.
\]

Applying the interior Harnack inequality \cite{GilbargTrudinger2001} over a finite chain of balls in $D_\varepsilon$, we obtain
\[
\sup_{\xi\in K_\varepsilon}\widetilde w_r(\xi)
\le
C\inf_{\xi\in K_\varepsilon}\widetilde w_r(\xi),
\]
where $C$ depends only on $N$ and $\varepsilon$.

Scaling back gives
\[
\sup_{\widetilde x\in rK_\varepsilon}
\widetilde w(\widetilde x)
\le
C\inf_{\widetilde x\in rK_\varepsilon}
\widetilde w(\widetilde x).
\]
Finally, the definition of $\tilde w$ and its continuity
across $\Sigma$ imply
\[
\sup_{x\in\Omega_r^\varepsilon}w(x)
=
\sup_{\widetilde x\in rK_\varepsilon}
\widetilde w(\widetilde x),
\qquad
\inf_{x\in\Omega_r^\varepsilon}w(x)
=
\inf_{\widetilde x\in rK_\varepsilon}
\widetilde w(\widetilde x).
\]
The desired estimate follows.
\end{proof}

Fix $\varepsilon=1/8$ in Lemma~\ref{lem:harnack}. Then there exist constants $C(N)\ge1$ and $0<r_0<\delta /8$ such that
\[
\sup_{\Omega_r^{1/8}}w
\le C\inf_{\Omega_r^{1/8}}w
\qquad\text{for every }0<r<r_0.
\]
Define
\[
f(r):=\frac{1}{|S^{N-1}_+|}
\int_{S^{N-1}_+}w(r\sigma)\,\mathrm{d}\sigma.
\]
Comparing $w$ with its hemispherical average gives
\[
C_1f(|x|)\le w(x)\le C_2f(|x|),
\qquad x\in B_{r_0}^+,
\]
where $C_1=C^{-1}$ and $C_2=C$ depend only on $N$.
 
In terms of $v$, this becomes
\begin{equation}
    C_1 g(t) \phi_1(\sigma) \leq v(t, \sigma) \leq C_2 g(t) \phi_1(\sigma),
\end{equation}
where $g(t)=e^{-Nt}f(e^{-t})$ represents the radial component. Integrating against $\phi_1$ and using the definition of $z$, we obtain
\begin{equation}\label{eq: v ineq}
 \frac{C_{1}}{C_{2}} \frac{z(t)}{\|\phi_1\|_{L^2(S_+^{N-1})}^2} \phi_1(\sigma) \leq  v(t, \sigma) \leq \frac{C_{2}}{C_{1}} \frac{z(t)}{\|\phi_1\|_{L^2(S_+^{N-1})}^2} \phi_1(\sigma).
\end{equation}
By \eqref{eq: v ineq}, 
\begin{equation}
    \int_{S_+^{N-1}} v^{\frac{N+1}{N-1}} \phi_1 \mathrm{d}\sigma \leq \left( \frac{C_{2}}{C_{1}\|\phi_1\|_{L^2}^2} \right)^{\frac{N+1}{N-1}}z(t)^{\frac{N+1}{N-1}}\int_{\mathbb{S}_+^{N-1}} \phi_1^{\frac{2N}{N-1}} \mathrm{d}\sigma = C_0 z(t)^{\frac{N+1}{N-1}},
\end{equation}
where $C_0>0$ depends only on $N$. Combining this with \eqref{eq:projection-inequality}, we obtain
\begin{equation}
0\le -(z''+Nz')\le C_0z^{\frac{N+1}{N-1}}
\qquad\text{for }t>T.
\label{eq:z-inequality}
\end{equation}

Since $v>0$ and $\phi_1>0$ in $S^{N-1}_+$, we have
$z(t)>0$. The zero-mass condition gives
\begin{equation}\label{eq:z intfy}
    \lim_{t\to\infty}z(t)=0.
\end{equation}

Hence, there exists $T_1>T$ such that $z'(T_1)<0$.
Moreover, \eqref{eq:z-inequality} implies
\[
\bigl(e^{Nt}z'(t)\bigr)'\le0.
\]
so $z'(t)<0$ for all $t\geq T_1$.

Define the phase-plane variable $\omega$ by
\begin{equation}\label{eq:omega define}
\omega(z(t)):=-\frac{dz}{dt}\qquad t>T_1.
\end{equation}
Then
\begin{equation}
N-\frac{C_0z^\frac{N+1}{N-1}}{\omega(z)}
\le \omega'(z)\le N
\qquad\text{for }0<z<z(T_1).
\label{eq:omega-inequality}
\end{equation}

In addition, $(e^{Nt}z_t)'\le 0$ yields
\[
-z'(s)\ge e^{-N(s-t)}(-z'(t))>0
\qquad\text{for }s\ge t\ge T_1.
\]
Integrating over $[t,\infty)$ and using \eqref{eq:z intfy}, we obtain
\[
z(t)=\int_t^\infty -z'(s)\,\mathrm{d}s
\ge \frac{-z'(t)}{N}.
\]
Thus $0<\omega(z)\leq Nz$, and in particular,
\begin{equation}
\lim_{z\to 0}\omega(z)=0.
\label{eq:omega-limit}
\end{equation}

The next lemma is used to distinguish the three possible behaviors of $\omega$ near $z=0$.
\begin{lem}\label{lem5.2}
Let $\omega$ be the positive function satisfying \eqref{eq:omega-inequality} and \eqref{eq:omega-limit}, and let $A$ and $q$ be fixed positive constants. Suppose that 
$$\omega(z_{j})=Az_{j}^{q}$$
for some strictly decreasing sequence $(z_j)$ with
$\lim_{j\to\infty}z_j=0$. If $q=1$, then $A=N$. If $q=\frac{N+1}{N-1}$, then $A\le \frac{C_{0}}{N}$
\end{lem}
\begin{proof}
With $a=(\frac{N^2}{C_0})^{\frac{N-1}{2}}$, the result follows by applying \cite[Lemma~6.2]{taliaferro2006isolated} with $n=N+1$ to $\omega_1(s)=\frac{\omega(as)}{Na}$ and at the points $s_j=\frac{z_j}{a}$.
\end{proof}

Fix $\varepsilon \in (0,\frac{1}{2} )$. By Lemma~\ref{lem5.2}, neither of the equations
$$ \omega(z)=(N-\varepsilon)z\qquad and \qquad \omega(z)=\frac{C_0}{N-\varepsilon}z^{\frac{N+1}{N-1}} $$
has any  solution arbitrarily close to zero.
Since $\frac{N+1}{N-1}>1$, exactly one of the following
cases holds for all sufficiently small $z>0$:
\begin{align}
(N-\varepsilon)z
&<\omega(z)\leq Nz,
\label{eq:case1}\\
\frac{C_0}{N-\varepsilon}z^{\frac{N+1}{N-1}}
&<\omega(z)<(N-\varepsilon)z,
\label{eq:case2}\\
0<\omega(z)
&<\frac{C_0}{N-\varepsilon}z^{\frac{N+1}{N-1}}.
\label{eq:case3}
\end{align}

We now show that neither \eqref{eq:case1} nor \eqref{eq:case2} can hold. Suppose that \eqref{eq:case1} holds. By \eqref{eq:omega define}, we obtain $z(t)= O(e^{-(N-\varepsilon)t} )$ as $t \to \infty$. According to the relationship defined between  $z$ and $u$, this implies that $u$ is bounded in the neighborhood of the origin. By Lemma~\ref{lem:local-removability}, the singularity is removable, a contradiction.

Suppose instead that \eqref{eq:case2} holds. By \eqref{eq:omega-inequality} and  the lower bound in \eqref{eq:case2}, we have $\frac{d\omega }{dz} \ge \varepsilon $ for all sufficiently small $z>0$. Integrating from zero and using \eqref{eq:omega-limit} gives $\omega\ge \varepsilon z$. Substituting into \eqref{eq:omega-inequality} yields
\[
\frac{d\omega}{dz} \ge N-\frac{C_0z^{\frac{2}{N-1} } }{\varepsilon }.  
 \]
 
Letting $z\to 0^+$, this implies $\lim_{z\to 0^{+} } \frac{\omega (z)}{z} =N$. This contradicts the upper bound in  \eqref{eq:case2}. 

Consequently, \eqref{eq:case3} must hold. Recalling that $\omega(z(t))=-z_t(t)$, 
and there exists \(t_0>0\) such that, for all \(t\ge t_0\),
\begin{equation}
0<-z_t(t)
\le
\frac{C_0}{N-\varepsilon}z(t)^{\frac{N+1}{N-1}}
\end{equation}
Hence, 
\begin{equation}
\frac{d}{dt}z(t)^{\frac{-2}{N-1}}
\le
\frac{2C_0}{(N-\varepsilon)(N-1)}.
\end{equation}
Integrating from \(t_0\) to \(t>t_0\), we obtain
\begin{equation}
z(t)^{-\frac{2}{N-1}}
\le
z(t_0)^{-\frac{2}{N-1}}
+
\frac{2C_0}{(N-\varepsilon)(N-1)}(t-t_0).
\end{equation}
It follows that
\begin{equation}\label{eq:z inf}
\liminf_{t\to\infty}
t^{\frac{N-1}{2}}z(t)\ge
\left(\frac{(N-\varepsilon)(N-1)}{2C_0}\right)^{\frac{N-1}{2}}.
\end{equation}

We now return to the original function \(u\). From the two-sided comparison established above,
\[
v(t,\sigma)
\ge
\frac{C_1}{C_2}
\frac{z(t)}{\|\phi_1\|_{L^2(S_+^{N-1})}^2}
\phi_1(\sigma).
\]
we obtain
\[
u(x)
\ge
\frac{C_1}{C_2\|\phi_1\|_{L^2(S_+^{N-1})}^2}
\frac{x_N}{|x|^N}\,z\!\left(\log\frac1{|x|}\right).
\]

Combining this estimate with \eqref{eq:z inf} yields
\begin{equation}\label{eq: log blow}
\liminf_{\substack{|x|\to0\\ x\in\mathbb R_+^N}}
\frac{|x|^N}{x_N}u(x)
\left(\log\frac1{|x|}\right)^{\frac{N-1}{2}}
\ge k_\varepsilon>0,
\end{equation}
where
\[
k_\varepsilon
=
\frac{C_1}
{C_2\|\phi_1\|_{L^2(S_+^{N-1})}^2}
\left(
\frac{(N-\varepsilon)(N-1)}{2C_0}
\right)^{\frac{N-1}{2}}.
\]
Since \(\varepsilon\in(0,\frac12)\) is arbitrary, letting
\(\varepsilon\to 0\) gives
\[
\liminf_{\substack{|x|\to0\\ x\in\mathbb R_+^N}}
\frac{|x|^N}{x_N}u(x)
\left(\log\frac1{|x|}\right)^{\frac{N-1}{2}}
\ge
\frac{C_1}
{C_2\|\phi_1\|_{L^2(S_+^{N-1})}^2}
\left(
\frac{N(N-1)}{2C_0}
\right)^{\frac{N-1}{2}}
>0.
\]

This completes the proof of the logarithmic lower bound asserted in statement~(iii) of Theorem~\ref{thm 1.2} with $\varphi \equiv 0$, thereby concluding the verification of Theorem~\ref{thm 1.2} with \(H_\varphi\equiv0\) under homogeneous Dirichlet data.

\section{Proof of Theorem~\ref{thm 1.2}}
We now prove Theorem~\ref{thm 1.2} in the general case $\varphi \not \equiv 0$. The boundary condition $u=\varphi$ on $\partial\mathbb R_+^N\setminus\{0\}$ implies that the boundary measure in this representation is given by
\[
\mathrm{d}\nu(y)=\varphi(y)\,\mathrm{d}y+\nu(\{0\})\,\mathrm{d}\delta_0(y).
\]
Consequently,
\begin{equation} \label{eq:representation 2}
u(x) = h x_N + \int_{\partial  \mathbb{R}_{+}^{N}} K(x, y) \varphi(y)\, \mathrm{d}y +\nu(\{0\})\frac{2}{N\omega_N}\frac{x_N}{|x|^N} + \int_{\mathbb{R}_{+}^{N}} G(x, y) \, \mathrm{d}\mu(y),
\end{equation}

set 
$$
H_{\varphi }=\int_{\partial  \mathbb{R}_{+}^{N}} K(x, y) \varphi(y)\, \mathrm{d}y, \qquad v=u-H_{\varphi }.
$$
The representation formula implies that $v \ge 0$ in
$\mathbb{R}^N_+$. Since $H_\varphi$ is harmonic, $v$ satisfies
\begin{equation}\label{eq:v-ineq}
\begin{cases}
0\leq -\Delta v
\leq (v+H_{\varphi})^{\frac{N+1}{N-1}}
& \text{in } \mathbb{R}_{+}^{N},\\[1mm]
v=0
& \text{on } \partial\mathbb{R}_{+}^{N}\setminus\{0\}.
\end{cases}
\end{equation}

The argument for the first two cases of Theorem~\ref{thm 1.2} with nonhomogeneous Dirichlet data essentially follows the same methodology as the homogeneous case.
As before, we first establish the uniform boundedness of $\frac{v(x)|x|^N}{x_N}$ near the origin and then show that the Green potential
$$L(x)=\int_{\mathbb{R}_{+}^{N}} G(x, y) \, \mathrm{d}\mu(y)$$
satisfies
$$\lim_{\substack{x\to0\\x\in\mathbb R^N_+}}
\frac{|x|^N}{x_N}L(x)=0.$$
We describe only the modifications required by the
nonhomogeneous boundary data.

For the uniform boundedness, we use the same rescalings as in the proof of the homogeneous case. The rescaled source $g_k$ is unchanged because $-\Delta v=-\Delta u$. However, the nonlinear estimate contains the additional term arising from $H_\varphi$. Since $H_\varphi$ is bounded near the origin, choose $M_0>0$ such that $H_\varphi\le M_0$ in a fixed neighborhood of the origin. For all sufficiently large $k$, its rescaled contribution is therefore bounded by
\[
\ell_k :=M_0r_k^{N-1}\to0.
\]
Thus, the right-hand sides of \eqref{eq:g_k upper}  and \eqref{eq:new g_k upper} acquire the additional constant $\ell_k$. In each case, we define $U_{k}$ by adding $\ell _{k}$ to the corresponding auxiliary function used in the case \(\varphi \equiv 0\). Then
\[
g_k^{\frac{N-1}{N+1}}\le U_k,
\qquad
0\le-\Delta U_k=g_k
\le U_k^{\frac{N+1}{N-1}}.
\]
The interior argument in Case~1 applies directly.

In Case~2, fix $\lambda>1$ and $0<R\le\frac{1}{2}$. We retain the cutoff $\phi$ from  the proof for the homogeneous case and test $-\Delta U_k=g_k $ with $U_k^{\lambda-1}\phi ^2\xi_N $ as before. Since $U_k=\ell_k$ on the flat boundary, the integration by parts produces the additional term
\[
-\frac{\ell_k^\lambda}{\lambda}
\int_{B_{2R}\cap\{\xi_N=0\}}\phi ^2 \,\mathrm{d}\xi'.
\]
Using $0\le \phi \le1$ and $U_k\ge\ell_k$, we estimate its absolute value by
$$\frac{\ell_k^\lambda}{\lambda}
\int_{B_{2R}\cap \{\xi_N=0\}}\phi ^2\,\mathrm{d}\xi'
\le C_\lambda\ell_k^\lambda R^{N-1}
\le\frac{C_\lambda}{R^2}
\int_{B_{2R}^+}U_k^\lambda\xi_N\,\mathrm{d}\xi.$$
Here and below, $C_\lambda>0$ denotes a constant depending only on $N$, $\lambda$, and the fixed cutoff profile. Its value may change from line to line, but it is independent of $k$ and $R$.

For the weighted Sobolev step, we replace the function in Claim~\ref{cla: sobolev condition} by
\[
F_k=\bigl(U_k^{\lambda/2}-\ell_k^{\lambda/2}\bigr)\phi ,
\]
extended by zero outside $B_{2R}^+$. This function vanishes on the flat boundary, and the regularity argument in Claim~\ref{cla: sobolev condition} shows that its zero extension belongs to the required weighted Sobolev space. The identities
\[
U_k^{\lambda/2}\phi =F_k+\ell_k^{\lambda/2}\phi ,
\qquad
\nabla F_k
=\nabla(U_k^{\lambda/2}\phi )
-\ell_k^{\lambda/2}\nabla\phi ,
\]
allow us to compare the corresponding norm and gradient terms. With the same radial choice of $\eta$, the additional terms satisfy
\[
\ell_k^\lambda
\left(
\int_{B_{2R}^+}
\phi^{\frac{2(N+1)}{N-1}}\xi_N\,\mathrm{d}\xi
\right)^{\frac{N-1}{N+1}}
+\ell_k^\lambda
\int_{B_{2R}^+}|\nabla\phi|^2\xi_N\,\mathrm{d}\xi\
\le C\ell_k^\lambda R^{N-1}
\le\frac{C}{R^2}
\int_{B_{2R}^+}U_k^\lambda\xi_N\,\mathrm{d}\xi.
\]
Combining these bounds with the energy and weighted Sobolev estimates yields
\[
\left(
\int_{B_{2R}^+}
(U_k^{\lambda/2}\phi)^{\frac{2(N+1)}{N-1}}
\xi_N\,\mathrm{d}\xi
\right)^{\frac{N-1}{N+1}}\le
C_\lambda\int_{B_{2R}^+}
(-\Delta U_k)U_k^{\lambda-1}\phi^2\xi_N\,\mathrm{d}\xi
+\frac{C_\lambda}{R^2}
\int_{B_{2R}^+}U_k^\lambda\xi_N\,\mathrm{d}\xi,
\]

By the same absorption argument, together with the weighted mass estimate \eqref{eq:new g_k limit}, we obtain the same iteration estimate as in the proof for the homogeneous case. Since $\ell_k\to0$, the initial integrability estimate is also preserved, and the subsequent finite-step iteration and kernel estimates proceed as before.

To establish the stated asymptotic estimate for $L$, we follow the proof of Lemma \ref{lemma:4.1}. The only modification concerns the local estimate for $-\Delta v$, which becomes
\begin{equation}
\label{eq:delta_v_estimate}
   0\le -\Delta v \le (v+H_{\varphi})^{\frac{N+1}{N-1}} \le 2^{\frac{2}{N-1}} \big( v^{\frac{N+1}{N-1}} + H_{\varphi}^{\frac{N+1}{N-1}} \big) \le \frac{C_1}{|x|^{N+1}} + C_2.
\end{equation}
where $C_1$ and $C_2$ are positive constants, with $C_2$ depending on a local bound for $ H_\varphi$. The additional constant term $C_2$ contributes to $L_{1,1}$ a term of order $x_Nr(x)$, which is $o(\frac{x_N}{|x|^N})$. Thus, the estimates established in the homogeneous case remain valid, yielding the desired asymptotic estimate for $L$. The first two alternatives in Theorem \ref{thm 1.2} then follow by the corresponding arguments.

It remains to consider the case where the origin is a non-removable singularity and $\nu(\{0\})=0$. The representation formula gives 
$$v(x):=u(x)-H_\varphi(x)=hx_N+\int_{\mathbb R^N_+}G(x,y)\, \mathrm{d}\mu(y),\qquad x\in \mathbb{R}_+^N.$$

 Since $u\in C^2(\mathbb R^N_+)$, the measure $\mu$ has the continuous density $-\Delta u$, which we also denote by $\mu(x)$. To reduce the problem to the homogeneous case, we split the source term using suitable cutoffs. The remainder generates a potential that is regular near the origin, whereas the retained part (supported where \(u\) is large) carries the singular behavior. 
 
 Fix $\varepsilon > 0$ and take $\rho>0$ sufficiently small. Set $M=\sup_{\overline{B_{2\rho}^+}}H_\varphi<\infty$, and choose $L>M+1$ sufficiently large so that $\frac{M}{L}<\frac{\varepsilon }{1+\varepsilon } $.

Select cutoff functions $\eta \in C_0^\infty(\mathbb{R}^N)$ and $\chi \in C^\infty(\mathbb{R})$, both taking values in $\left[0,1\right]$, such that
$$\eta = 1 \text{ in } B_\rho, \quad \text{supp}\, \eta \subset B_{2\rho}, $$
$$\chi(t) = 0 \quad \text{for } t \le L, \quad \chi(t) = 1 \quad \text{for }  t \ge 2L. $$

Write $\mu=\mu_1+\mu_2$, where $$\mu_1(x)=\eta(x)\chi(u(x))\mu(x),
\qquad \mu_2 =  \mu(x)(1 - \chi(u(x))),$$ 
and let $\mathrm{d}\mu_i(x)=\mu_i(x)\,\mathrm{d}x \text{ for }i=1,2$. Define 
$$w = \int_{\mathbb{R}^N_+} G(x,y) \, \mathrm{d}\mu_1(y).$$

\begin{cla}\label{cla: space}
 The function $w$ belongs to 
 $$ C^{2}(\mathbb{R}_{+}^{N}  ) \cap C^{0}(\overline{\mathbb{R}}_+^N\setminus \left \{ 0 \right \}  ) $$
 and vanishes on $\partial\mathbb{R}_+^N\setminus \left \{ 0 \right \} $
\end{cla}

\begin{proof}
Since $0\le \mu_1\le \mu$, the positivity of $G(x,y)$ and  the representation of $v$ imply $0\le w\le v$ in $\mathbb{R}^N_+$. Since $v$ extends continuously to $\partial\mathbb R^N_+\setminus\{0\}$ with boundary value zero, so does $w$.

To prove interior regularity, set $$T(t) = \int_0^t \chi(s) \, \mathrm{d}s \qquad p(x) = \eta(x) T(u(x)).$$
Using $T'(t) = \chi(t)$ and $-\Delta u=\mu$, we obtain
$$
    -\Delta p(x) = \mu_1 - e,
$$
where $e = \eta \chi'(u) |\nabla u|^2 + 2\chi(u) \nabla \eta \cdot \nabla u + T(u) \Delta \eta$.

since $u \in C^2(\mathbb R^N_+)$, we have
$p\in C^2(\mathbb R^N_+)$ and 
$e\in C^1_{\mathrm{loc}}(\mathbb R^N_+)$.
On the other hand, $-\Delta w = \mu_1$ in the sense of distributions. Therefore,
\begin{equation*}
    -\Delta (w-p) = e\text{ in  } \mathbb{R}_+^N.
\end{equation*}
The interior elliptic regularity implies $w-p\in C^{2,\alpha}_{\mathrm{loc}}(\mathbb R^N_+)$ for every $0<\alpha<1 $. Thus $ w \in C^2(\mathbb{R}^N_+)$, as claimed.
\end{proof}

Next, we estimate the contribution of $\mu_2$. In $B_\rho$, we have $\eta=1$, so $\mu_2 =  \mu(x)(1 - \chi(u(x)))$. In particular,  $\mu_2(x)=0$ whenever $u(x)\ge 2L$, while at points where $u(x) < 2L$, we have 
$0\le\mu_2(x)\le \mu(x)\le u(x)^{\frac{N+1}{N-1}} \le(2L)^{\frac{N+1}{N-1}}
$. Moreover, since $u \in C^0({\overline{\mathbb{R}_+^N}}\setminus\left\{0\right\})$, the function $u$ is bounded on $K_{\rho}=\left\{x\in\overline{\mathbb{R}_+^N} :\rho \le\left | x \right | \le 4\rho \right\}$. 

Taking $C_1=\max\left\{2L,\max_{K_\rho}u\right\}$, we obtain
$$0\le\mu_2(x)\le C_1^{\frac{N+1}{N-1}}
\qquad\text{in }B_{4\rho}^+.$$

Let $$d:=v - w = h x_N + \int_{\mathbb{R}^N_+} G(x,y) \, \mathrm{d}\mu_2.$$
Then $0\le d\le v$, and $d$ extends continuously to the flat boundary away from the origin  with  boundary value zero. Moreover,
\[
0\le-\Delta d=\mu_2
\le C_1^{\frac{N+1}{N-1}}
\qquad\text{in }B_{4\rho}^+,
\]
and
\[
0\le\frac{|x|^N}{x_N}d(x)
\le\frac{|x|^N}{x_N}v(x)\to 0
\quad\text{as }x\to0\text { in }\mathbb{R}^N_+ .
\]
Lemma~\ref{lem:local-removability} therefore yields a constant $C>0$ such that 
$$d(x) \le C x_N \qquad \text{ in } B_{2\rho}^+.$$
Hence, $d$ extends continuously to the origin with $d(0)=0$, and local boundary regularity gives a $C^{1,\alpha}$ extension of $d$ to the flat boundary near the origin for every $0<\alpha<1$.

Define $z = w + 2C x_N,\ x\in\mathbb R^N_+$. By Claim~\ref{cla: space}, 
$z \in C^{2}(\mathbb{R}_{+}^{N}  ) \cap C^{0}(\overline{\mathbb{R}}_+^N\setminus \left \{ 0 \right \}  )$, and $z(x)=0$ on $\partial\mathbb R^N_+\setminus\{0\}$. The bound on $d$ gives 
$$0 \le z-v=2Cx_N-d\le 2Cx_N,\qquad \text{ in } B_{2\rho}^+.$$ 
Consequently,
\begin{equation}\label{eq:y-smallness}
\lim_{\substack{x\to0\\x\in B_{\rho}^{+}}}
\frac{|x|^{N}}{x_{N}}\,z(x)= \lim_{\substack{x\to0\\x\in B_{\rho}^{+}}}
\frac{|x|^{N}}{x_{N}}\,v(x)=0.
\end{equation}

Whenever $\mu_1(x)>0$, we have $x\in B_{2\rho}^+$ and $u(x)>L$. By the choice of $L$, it follows that
$$
z(x)\ge u(x)\left(1-\frac{M}{u(x)}\right)
\ge u(x)\left(1-\frac{M}{L}\right)
\ge\frac{u(x)}{1+\varepsilon}.
$$
and hence 
$$\mu_1(x)\le\mu(x)\le u(x)^{\frac{N+1}{N-1}} \le (1+\varepsilon)^{\frac{N+1}{N-1}}
z(x)^{\frac{N+1}{N-1}}.$$
Note that this inequality holds trivially when $\mu_1(x)=0$, since $z\ge 0$. Since $-\Delta z=\mu_1$ in $\mathbb R_+^N$, we conclude that
\begin{equation}\label{eq: z non normalized}
\begin{cases}
    0 \le -\Delta z(x) \le (1+\varepsilon)^{\frac{N+1}{N-1}} z(x)^{\frac{N+1}{N-1}} & \text{in } \mathbb{R}^N_+, \\
    z(x) = 0 & \text{on } \partial \mathbb{R}^N_+ \setminus \{0\}.
\end{cases}
\end{equation}
To normalize the coefficient in \eqref{eq: z non normalized}, set $\widetilde{z}:=(1
+\varepsilon)^{\frac{N+1}{2}} z$. Therefore, $\widetilde{z}$ satisfies 
\begin{equation}\label{eq: new z-local-ineq}
\begin{cases}
0\leq -\Delta \widetilde{z}\le\widetilde{z}^{\frac{N+1}{N-1}}
&  \text{in } \mathbb{R}^N_+,\\
\widetilde{z}=0
& \text{on } \partial \mathbb{R}^N_+ \setminus \{0\}.
\end{cases}
\end{equation}
and $$\lim_{\substack{x\to0\\x\in B_{\rho}^{+}}}
\frac{|x|^{N}}{x_{N}}\,\widetilde{z}(x)=0.$$

Since $\widetilde z$ is a positive constant multiple of $z$, the origin is a non-removable singularity of $\widetilde{z}$. Indeed, if $\widetilde{z}$ admitted a $C^{1,\alpha}$ extension to the origin, then so would $z$. Since $z-v$ and $H_\varphi$ are $C^{1,\alpha}$ up to the flat boundary near the origin, the identity
\[
u=H_\varphi+z-(z-v),
\]
would imply that $u$ also admits such an extension, possibly after decreasing $\alpha$, contrary to our assumption. 

Combined with the preceding limit, this implies that $\widetilde{z}$ falls into case~(iii) of Theorem \ref{thm 1.2} in the homogeneous setting. Rewriting the resulting estimate in terms of $z$, we obtain
\[
\liminf_{\substack{x\to0\\ x\in\mathbb{R}_{+}^{N}}}
\frac{|x|^{N}}{x_{N}}\,z(x)\left(\log\frac{1}{|x|}\right)^{\frac{N-1}{2}}\ge (1
+\varepsilon)^{-\frac{N+1}{2}}k_{N}.
\]

Since $0\le z-v \le 2Cx_N$ near the origin, we have 
\[
0\le \frac{|x|^N}{x_N}\bigl(z(x)-v(x)\bigr)
\left(\log\frac1{|x|}\right)^{\frac{N-1}{2}}\le 2C|x|^N \left(\log\frac1{|x|}\right)^{\frac{N-1}{2}}
\to 0.
\]
Consequently, $v$ satisfies the same lower bound. Since $v=u-H_{\varphi}$ is independent of $\varepsilon$, letting $\varepsilon\to 0$ yields
\[
\liminf_{\substack{x\to0\\ x\in\mathbb{R}_{+}^{N}}}
\frac{|x|^{N}}{x_{N}}\,v(x)\left(\log\frac{1}{|x|}\right)^{\frac{N-1}{2}}\ge k_{N}.
\]
This completes the proof of Theorem \ref{thm 1.2}

\bigskip
\begingroup
\normalfont\normalsize
\setlength{\parindent}{0pt}
\noindent Yaru Dong:
School of Mathematical Science, Nankai University, Tianjin, 30071, China\\
\textit{e-mail: }\normalfont\upshape 1120240034@mail.nankai.deu.cn 
\endgroup

\medskip

\noindent Shiguang Ma:
School of Mathematical Science and LPMC, Nankai University, Tianjin, 30071, China\\
\textit{e-mail: }\normalfont\upshape msgdyx8741@nankai.edu.cn \

\end{document}